\documentclass[11pt,reqno]{amsart}
\usepackage[T1]{fontenc}
\usepackage[utf8]{inputenc}
\usepackage{lmodern}
\usepackage{amsmath,amssymb,mathtools,mathrsfs}
\usepackage{microtype}
\usepackage[a4paper,margin=28mm]{geometry}
\usepackage{enumitem}
\usepackage{xcolor}
\usepackage{tikz}
\usepackage[colorlinks=true,linkcolor=blue!50!black,citecolor=blue!50!black,urlcolor=blue!50!black]{hyperref}

\numberwithin{equation}{section}
\newtheorem{theorem}{Theorem}[section]
\newtheorem{proposition}[theorem]{Proposition}
\newtheorem{lemma}[theorem]{Lemma}
\newtheorem{corollary}[theorem]{Corollary}
\theoremstyle{definition}
\newtheorem{definition}[theorem]{Definition}
\theoremstyle{remark}
\newtheorem{remark}[theorem]{Remark}

\newcommand{\R}{\mathbb R}
\newcommand{\Z}{\mathbb Z}
\newcommand{\N}{\mathbb N}
\newcommand{\C}{\mathbb C}
\newcommand{\RN}{\R^N}
\newcommand{\ZN}{\Z^N}
\newcommand{\eps}{\varepsilon}
\newcommand{\intR}{\int_{\RN}}
\newcommand{\norm}[1]{\left\|#1\right\|}

\newcommand{\dual}[2]{\left\langle #1,#2\right\rangle}
\newcommand{\dist}{\operatorname{dist}}
\newcommand{\id}{\operatorname{id}}
\newcommand{\ran}{\operatorname{ran}}
\newcommand{\Lin}{\mathcal L}
\newcommand{\Lper}[1]{L^\infty_{#1\text{-}\mathrm{per}}(\RN)}
\newcommand{\calV}{\mathscr V}
\newcommand{\calG}{\mathcal G}
\newcommand{\calA}{\mathcal A}
\newcommand{\calM}{\mathcal M}
\newcommand{\calP}{\mathcal P}
\newcommand{\calC}{\mathcal C}
\newcommand{\calZ}{\mathcal Z}
\newcommand{\calU}{\mathcal U}
\newcommand{\calS}{\mathcal S}
\newcommand{\Ehat}{\widehat E}

\newcommand{\betaq}{\beta_q}

\title[Monotonicity and breakdown of the ground state level]{Monotonicity and breakdown of the ground state level for periodic Schr\"odinger equations with competing nonlinearities}
\author{Bartosz Bieganowski}
\address[B. Bieganowski]{
\newline
\noindent Faculty of Mathematics, Informatics and Mechanics \newline
\noindent University of Warsaw \newline
\noindent ul.~Banacha~2, 02-097 Warsaw, Poland}
\email{bartoszb@mimuw.edu.pl}
\date{December 2026}

\begin{document}

\begin{abstract}
Let $N\geq3$ and $2<q<p<2^*$. We study the equation
$$-\Delta u+V(x)u=|u|^{p-2}u-\lambda|u|^{q-2}u \quad \mbox{in} \ \mathbb{R}^N,
$$
where $V$ is bounded and $\mathbb{Z}^N$-periodic and $0$ lies in a spectral gap of $-\Delta+V$ with spectrum on both sides of the gap.
We investigate how the ground state level, i.e. the infimum of the energy over all nontrivial solutions, depends on $\lambda$. For small $\lambda\geq0$ this level is positive and attained, and we show that it is a continuous, strictly increasing function of $\lambda$. In contrast, we prove that there is a nonempty open set of such potentials for which, for every sufficiently large $\lambda$, the equation has infinitely many geometrically distinct solutions whose energies tend to $-\infty$. Consequently, the ground state level equals $-\infty$, and no ground state exists.
\end{abstract}

\maketitle

\section{Introduction and main results}\label{sec:intro}

We consider the stationary nonlinear Schr\"odinger equation
\begin{equation}\label{eq:main}
 -\Delta u+V(x)u=|u|^{p-2}u-\lambda|u|^{q-2}u,
 \qquad u\in H^1(\RN),
\end{equation}
where
\begin{equation}\label{eq:exponents}
 N\geq3,\qquad 2<q<p<2^*:=\frac{2N}{N-2},\qquad \lambda>0.
\end{equation}
All function spaces in this paper are real; in particular, solutions, linearized operators and their kernels are considered in real spaces.

Equation \eqref{eq:main} describes standing waves of the time-dependent equation
\begin{equation}\label{eq:time}
 i\partial_t\Psi=-\Delta\Psi+\widetilde{V}(x)\Psi-|\Psi|^{p-2}\Psi
       +\lambda|\Psi|^{q-2}\Psi.
\end{equation}
Indeed, the ansatz $\Psi(t,x)=e^{-i\omega t}u(x)$ with real $u$ leads to \eqref{eq:main} with $V=\widetilde{V}-\omega$. Periodic Schr\"odinger models of this type describe, among other phenomena, light propagation in photonic crystals and matter waves in optical lattices; see Pankov \cite{Pankov} and Pelinovsky, Sukhorukov and Kivshar \cite{PSK}. The two powers in \eqref{eq:time} represent competing focusing and defocusing responses of the medium. If $\omega$ lies in a spectral gap of $-\Delta+\widetilde{V}$, then $0\notin\sigma(-\Delta+V)$; localized standing waves in this regime are called \emph{gap solitons}.

For sufficiently regular decaying solutions, \eqref{eq:time} conserves the mass $\intR|\Psi|^2\,dx$ and the Hamiltonian
\[
 \mathscr H_\lambda(\Psi)=\frac12\intR\bigl(|\nabla\Psi|^2+\widetilde{V}|\Psi|^2\bigr)\,dx
 -\frac1p\intR|\Psi|^p\,dx+\frac\lambda q\intR|\Psi|^q\,dx.
\]
Writing $|u|_r:=\norm{u}_{L^r(\RN)}$ for $1\leq r\leq\infty$, the action at frequency $\omega$ is
\begin{equation}\label{eq:energy}
 J_{\lambda,V}(u)=\mathscr H_\lambda(u)-\frac\omega2|u|_2^2
 =\frac12\intR\bigl(|\nabla u|^2+Vu^2\bigr)\,dx
   -\frac1p|u|_p^p+\frac\lambda q|u|_q^q,
   \qquad u\in H^1(\RN).
\end{equation}
We call $J_{\lambda,V}$ the \emph{energy functional}. It is of class $C^2$ (Lemma~\ref{lem:powers}), and its critical points are exactly the weak solutions of \eqref{eq:main}.

Let $L^\infty_{\rm per}(\RN)$ be the real Banach space of essentially bounded $\ZN$-periodic functions, with the norm $|\cdot|_\infty$, and put $L_V:=-\Delta+V$. For $V\in L^\infty(\RN)$ the operator $L_V$ is self-adjoint in $L^2(\RN)$ with domain $H^2(\RN)$. We assume
\begin{equation*}\tag{V}\label{ass:V}
 V\in L^\infty_{\rm per}(\RN),\qquad
 0\notin\sigma(L_V),\qquad \sigma(L_V)\cap(-\infty,0)\ne\emptyset,
\end{equation*}
and denote by $\calV\subset L^\infty_{\rm per}(\RN)$ the set of potentials satisfying \eqref{ass:V}. Since $\sigma(L_V)$ is bounded below and unbounded above, \eqref{ass:V} means that $0$ lies in a bounded spectral gap of $L_V$; then $J_{\lambda,V}$ is \emph{strongly indefinite}, i.e.\ its quadratic part is negative definite on an infinite-dimensional subspace. A constant potential $V\equiv c$ has $\sigma(L_V)=[c,\infty)$, so $\calV$ contains no constant functions; on the other hand, $\calV$ is nonempty and open (Remark~\ref{rem:gaps} and Lemma~\ref{lem:splitting}).

Define the ground state level
\begin{equation}\label{eq:c}
 c_V(\lambda):=\inf\bigl\{J_{\lambda,V}(u):
             u\ne0,\ J'_{\lambda,V}(u)=0\bigr\},
\end{equation}
with the convention $\inf\emptyset=\infty$. A \emph{ground state} is a nontrivial critical point at which this infimum is attained.

For $\lambda=0$, \eqref{eq:main} is the classical periodic Schr\"odinger equation with a focusing power nonlinearity; for $V\in\calV$ it has a ground state and $c_V(0)>0$ \cite[Theorem~8]{Pankov}, \cite[Theorem~1.1]{SW}. For small $\lambda>0$, existence of solutions follows from the linking theorem of Bernini and Bieganowski \cite{BB}, and a ground state was obtained in \cite[Theorem~4.2]{Bsmall}; in that regime again $c_V(\lambda)>0$, and in fact $c_V(\lambda)$ is bounded below by a positive constant independent of $\lambda$ (see \cite[Corollary~4.6]{Bsmall} and the proof of \cite[Proposition~4.5]{Bsmall}). Multiplicity of critical orbits for strongly indefinite functionals with a sign-changing nonlinear part was studied by Bernini, Bieganowski and Strzelecki \cite{BBS}. Existence for every sufficiently large $\lambda$ was proved in \cite{Blarge} by a truncation argument. That construction minimizes an auxiliary functional and does not identify a ground state of $J_{\lambda,V}$; it does, however, produce solutions with negative energy, so that $c_V(\lambda)<0$ for large $\lambda$. Negative critical values are possible because at every critical point $u$
\begin{equation}\label{eq:criticalenergy}
 J_{\lambda,V}(u)=J_{\lambda,V}(u)-\frac12J'_{\lambda,V}(u)u
 =\frac{p-2}{2p}|u|_p^p-\lambda\frac{q-2}{2q}|u|_q^q.
\end{equation}

Two solutions $u_1,u_2$ are called \emph{geometrically distinct} if $u_1\ne\pm T_ku_2$ for every $k\in\ZN$, where $T_ku:=u(\cdot-k)$. Our first result shows that, for an open set of potentials and all large $\lambda$, the ground state level is $-\infty$.

\begin{theorem}\label{thm:open}
Assume \eqref{eq:exponents}. There exist $V_*\in\calV$, $r_*>0$ and $\lambda_*>0$ with the following property. If
\[
 W\in L^\infty_{\rm per}(\RN),\qquad |W-V_*|_\infty<r_*,
\]
then $W\in\calV$, and for every $\lambda\geq\lambda_*$ equation \eqref{eq:main} with $V=W$ has a sequence $(U_m)\subset H^1(\RN)$ of pairwise geometrically distinct nontrivial solutions such that
\[
 J_{\lambda,W}(U_m)\longrightarrow-\infty \qquad(m\to\infty).
\]
In particular, $c_W(\lambda)=-\infty$, and \eqref{eq:main} has no ground state for these $W$ and $\lambda$.
\end{theorem}

The solutions $U_m$ are multibump solutions, which means that $U_m$ is close in $H^1(\RN)$ to a sum of $m$ far-apart lattice translates of one nondegenerate solution with negative energy (Theorem~\ref{thm:conditional} and Section~\ref{sec:gluing}).

For $\lambda=0$ and small $\lambda>0$ the situation is the opposite, namely $c_V(\lambda)>0$, and it is attained \cite{Pankov,SW,Bsmall}. Our second result shows that, in this regime, the ground state level depends monotonically on $\lambda$. Here we also allow $\lambda=0$ in \eqref{eq:main}, and $E_V^+$, $E_V^-$ denote the positive and negative spectral subspaces of $L_V$ in $H^1(\RN)$ (see Section~\ref{sec:prelim}).

\begin{theorem}\label{thm:monotone}
Assume \eqref{eq:exponents} and let $V\in\calV$. There is $\lambda_0>0$ such that, for every $\lambda\in[0,\lambda_0)$, equation \eqref{eq:main} has a ground state, and the function $\lambda\mapsto c_V(\lambda)$ is positive, continuous and strictly increasing on $[0,\lambda_0)$. Moreover, for every $\lambda\in[0,\lambda_0)$,
\begin{equation}\label{eq:minimaxsmall}
 c_V(\lambda)=\inf_{e\in E_V^+\setminus\{0\}}\ \max_{t\geq0,\ v\in E_V^-}J_{\lambda,V}(te+v).
\end{equation}
\end{theorem}

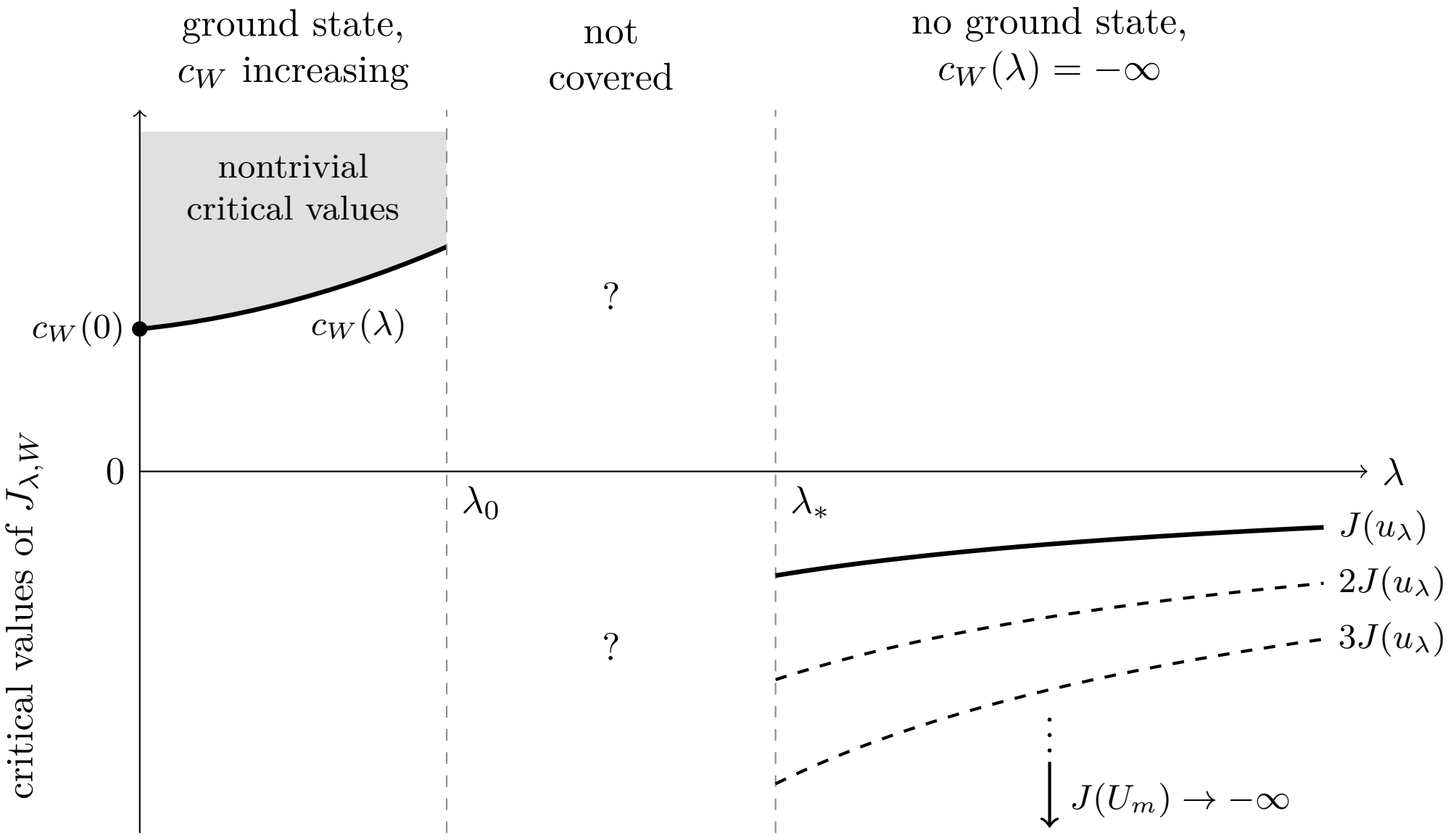
\begin{figure}[t]
\centering
\begin{tikzpicture}[x=1cm,y=1cm,font=\small]
 \def\la{2.8}\def\ls{5.8}\def\xe{10.8}
 \fill[black!12] (0,1.3) .. controls (1.0,1.4) and (2.0,1.7) .. (\la,2.05) -- (\la,3.1) -- (0,3.1) -- cycle;
 \draw[very thick] (0,1.3) .. controls (1.0,1.4) and (2.0,1.7) .. (\la,2.05);
 \node[font=\footnotesize,align=center] at ({\la/2},2.6) {nontrivial\\ critical values};
 \node[font=\footnotesize,below] at (2.0,1.62) {$c_W(\lambda)$};
 \fill (0,1.3) circle (2pt);
 \node[font=\footnotesize,left] at (0,1.3) {$c_W(0)$};
 \draw[dashed,black!45] (\la,-3.3) -- (\la,3.3);
 \draw[dashed,black!45] (\ls,-3.3) -- (\ls,3.3);
 \draw[->] (0,0) -- (\xe+0.4,0) node[right] {$\lambda$};
 \draw[->] (0,-3.3) -- (0,3.3);
 \node[left] at (0,0) {$0$};
 \node[rotate=90] at (-1.05,-1.3) {critical values of $J_{\lambda,W}$};
 \node[below right] at (\la,0) {$\lambda_0$};
 \node[below right] at (\ls,0) {$\lambda_*$};
 \node at ({(\la+\ls)/2},1.6) {?};
 \node at ({(\la+\ls)/2},-1.6) {?};
 \draw[very thick,domain=\ls:\xe,samples=40] plot (\x,{-0.95*\ls/\x});
 \node[font=\footnotesize,right] at (\xe,{-0.95*\ls/\xe}) {$J(u_\lambda)$};
 \foreach \m in {2,3}{
   \draw[thick,dashed,domain=\ls:\xe,samples=40] plot (\x,{-0.95*\m*\ls/\x});
   \node[font=\footnotesize,right] at (\xe,{-0.95*\m*\ls/\xe}) {$\m J(u_\lambda)$};
 }
 \node at (8.3,-2.3) {$\vdots$};
 \draw[->,thick] (8.3,-2.65) -- (8.3,-3.25);
 \node[font=\footnotesize,right] at (8.35,-3.0) {$J(U_m)\to-\infty$};
 \node[align=center,anchor=south] at ({\la/2},3.35) {ground state,\\ $c_W$ increasing};
 \node[align=center,anchor=south] at ({(\la+\ls)/2},3.35) {not\\ covered};
 \node[align=center,anchor=south] at ({(\ls+\xe)/2},3.35) {no ground state,\\ $c_W(\lambda)=-\infty$};
\end{tikzpicture}
\caption{Schematic picture of the critical values of $J=J_{\lambda,W}$ for a potential $W$ as in Theorem~\ref{thm:open}.
For $0\leq\lambda<\lambda_0$, with $\lambda_0$ as in Theorem~\ref{thm:monotone}, a ground state exists \cite{Pankov,SW,Bsmall}, and the ground state level $c_W(\lambda)>0$ is a continuous, strictly increasing function of $\lambda$ (Theorem~\ref{thm:monotone}); all nontrivial critical values lie in $[c_W(\lambda),\infty)$. For $\lambda\geq\lambda_*$, the solid curve is the energy of the nondegenerate solution $u_\lambda=u_{\lambda,W}$; it is negative, strictly increasing in $\lambda$ and tends to $0$ as $\lambda\to\infty$ (Corollary~\ref{cor:branch}). For every such $\lambda$ and every $m$ there are $m$-bump solutions, built from $m$ far-apart translates of $u_\lambda$, whose energies are arbitrarily close to $mJ(u_\lambda)$ (Proposition~\ref{prop:gluing}). The dashed curves $\lambda\mapsto mJ(u_\lambda)$, $m=2,3$, show levels that belong to the closure of the set of critical values (Proposition~\ref{prop:gluing}). 
The range $\lambda_0\leq\lambda<\lambda_*$ is not covered by these results.}
\label{fig:summary}
\end{figure}

For $\lambda=0$, \eqref{eq:minimaxsmall} is the minimax characterization of Szulkin and Weth \cite[(1.7)]{SW}. For $\lambda>0$ the nonlinearity $|u|^{p-2}u-\lambda|u|^{q-2}u$ violates the monotonicity condition on which \cite{SW} relies, and the existence of a ground state in \cite{Bsmall} is proved by minimization over the set of critical points, without a minimax characterization. Figure~\ref{fig:summary} summarizes Theorems~\ref{thm:open} and~\ref{thm:monotone} for the potentials of Theorem~\ref{thm:open}.

We now explain the strategy of the proof of Theorem~\ref{thm:open}. The substitution $u=\lambda^{-1/(q-2)}v$ transforms \eqref{eq:main} into $L_Vv+|v|^{q-2}v=\lambda^{-(p-2)/(q-2)}|v|^{p-2}v$ (see Section~\ref{sec:continuation}). As $\lambda\to\infty$ we obtain the defocusing equation (cf.\ \cite{Blarge})
\begin{equation}\label{eq:defocusing}
 L_Vv+|v|^{q-2}v=0,\qquad v\in H^1(\RN).
\end{equation}
Following \cite{Pankov,SW}, we associate with \eqref{eq:defocusing} the functional
\begin{equation}\label{eq:Phi}
 \Phi_V(v)=-\frac12\intR\bigl(|\nabla v|^2+Vv^2\bigr)\,dx-\frac1q|v|_q^q,
 \qquad v\in H^1(\RN),
\end{equation}
whose sign is chosen so that $\Phi_V$ is positive at its nontrivial critical points. Indeed, at every critical point,
\begin{equation}\label{eq:auxcritical}
 \Phi_V(v)=\Phi_V(v)-\frac12\Phi'_V(v)v=\betaq|v|_q^q,
 \qquad \betaq:=\frac{q-2}{2q}.
\end{equation}
Put
\begin{equation}\label{eq:groundaux}
 d_V:=\inf\{\Phi_V(v):v\ne0,\ \Phi'_V(v)=0\},\qquad
 \calG_V:=\{v\ne0:\Phi'_V(v)=0,\ \Phi_V(v)=d_V\}.
\end{equation}
For $V\in\calV$ one has $d_V>0$ and $\calG_V\ne\emptyset$ by \cite[Theorem~8]{Pankov} and \cite[Theorem~4.1]{SW}; see Proposition~\ref{prop:ground}.

\begin{definition}\label{def:nondeg}
A critical point $u$ of a $C^2$ functional $J\colon H^1(\RN)\to\R$ is \emph{nondegenerate} if $\ker J''(u)=\{0\}$, where $J''(u)\in\Lin(H^1(\RN),H^{-1}(\RN))$.
For a solution $v$ of \eqref{eq:defocusing} we have $\Phi''_V(v)=-A_{V,v}$, where
\[
 A_{V,v}:=L_V+(q-1)|v|^{q-2}\colon H^1(\RN)\longrightarrow H^{-1}(\RN);
\]
thus $v$ is nondegenerate if and only if $\ker A_{V,v}=\{0\}$.
We denote by $\calA_q$ the set of all $V\in\calV$ for which \eqref{eq:defocusing} has at least one nondegenerate nontrivial solution.
\end{definition}

All second derivatives considered in this paper are compact perturbations of the isomorphism $L_V\colon H^1(\RN)\to H^{-1}(\RN)$ or of $-L_V$, hence Fredholm operators of index zero (Lemma~\ref{lem:powers}). Therefore a critical point is nondegenerate if and only if its second derivative is an isomorphism $H^1(\RN)\to H^{-1}(\RN)$.

The first step of the proof gives Theorem~\ref{thm:open} for every potential in $\calA_q$ and shows that $\calA_q$ is open.

\begin{theorem}\label{thm:conditional}
Let $V\in\calA_q$, and let $v_0$ be a nondegenerate nontrivial solution of \eqref{eq:defocusing}. There exist $r_V>0$ and $\lambda_V>0$ such that the following hold for every $W\in L^\infty_{\rm per}(\RN)$ with $|W-V|_\infty<r_V$.
\begin{enumerate}[label=\textup{(\alph*)}]
\item $W\in\calA_q$. In particular, $\calA_q$ is open in $L^\infty_{\rm per}(\RN)$.
\item For every $\lambda\geq\lambda_V$, equation \eqref{eq:main} with $V$ replaced by $W$ has a nondegenerate solution $u_{\lambda,W}$ with $J_{\lambda,W}(u_{\lambda,W})<0$, and a sequence $(U_m)$ of pairwise geometrically distinct solutions such that
\begin{equation}\label{eq:multintro}
 J_{\lambda,W}(U_m)=mJ_{\lambda,W}(u_{\lambda,W})+o(1),\qquad
 |U_m|_2^2=m|u_{\lambda,W}|_2^2+o(1)
 \qquad(m\to\infty).
\end{equation}
\item For $W=V$, as $\lambda\to\infty$,
\begin{align}
 u_{\lambda,V}&=\lambda^{-1/(q-2)}\bigl(v_0+o(1)\bigr)
                         \quad\text{in }H^1(\RN),\label{eq:branchintro}\\
 J_{\lambda,V}(u_{\lambda,V})&=
 -\betaq|v_0|_q^q\,\lambda^{-2/(q-2)}
 -\frac1p|v_0|_p^p\,\lambda^{-p/(q-2)}
 +o\bigl(\lambda^{-p/(q-2)}\bigr).\label{eq:energyintro}
\end{align}
\end{enumerate}
\end{theorem}

The second step shows that $\calA_q\ne\emptyset$. For $\ell\in\N$ let $\Lper{\ell}$ be the space of essentially bounded $\ell\ZN$-periodic functions (period $\ell$ in each coordinate, not necessarily minimal), and let $\calV_\ell\subset\Lper{\ell}$ be the set of potentials satisfying the two spectral conditions in \eqref{ass:V}. Thus $\Lper{1}=L^\infty_{\rm per}(\RN)$ and $\calV=\calV_1\subset\calV_\ell$. For $W\in\calV_\ell$ the functional $\Phi_W$, the level $d_W$ and the set $\calG_W$ are defined by \eqref{eq:Phi} and \eqref{eq:groundaux} with $V$ replaced by $W$.

\begin{theorem}\label{thm:perturb}
Let $V\in\calV$. There exist an integer $\ell\geq1$, finitely many real smooth $\ell\ZN$-periodic functions $H_1,\ldots,H_s$ and $\rho>0$ such that
\[
 V_a:=V+\sum_{j=1}^s a_jH_j\in\calV_\ell
 \qquad\text{for all }a=(a_1,\ldots,a_s)\in B_\rho:=\{a\in\R^s:|a|<\rho\},
\]
and, for almost every $a\in B_\rho$, every element of $\calG_{V_a}$ is nondegenerate. For every such $a$, the dilated potential
\begin{equation}\label{eq:dilateintro}
 V_*(x):=\ell^2V_a(\ell x)
\end{equation}
belongs to $\calA_q$. Consequently, $\calA_q\ne\emptyset$.
\end{theorem}

Since $|V_a-V|_\infty\leq|a|\max_j|H_j|_\infty$, the perturbation $V_a-V$ can be taken arbitrarily small. The price is the enlarged period $\ell$, which is removed by the dilation \eqref{eq:dilateintro}. Theorem~\ref{thm:open} follows by applying Theorem~\ref{thm:conditional} to a potential $V_*$ given by Theorem~\ref{thm:perturb}; see Section~\ref{sec:completion}.

For the fixed-potential theory of critical points of $\Phi_V$ at the level $d_V$ we use the generalized Nehari manifold of Pankov \cite{Pankov} and Szulkin and Weth \cite{SW}. What is new in Section~\ref{sec:ground} is the continuous dependence of these critical points on the potential (Proposition~\ref{prop:parametercompact}).

Multibump solutions of periodic problems go back to S\'er\'e \cite{Sere} and Coti Zelati and Rabinowitz \cite{CZR}; see also Ackermann and Weth \cite{AckermannWeth} and Liu and Wang \cite{LiuWang1,LiuWang2}. For strongly indefinite problems see Alama and Li \cite{AlamaLi}, Ackermann \cite{Ackermann}, Chen \cite{Chen} and Kryszewski and Szulkin \cite{KSmultibump}. We obtain the multibump solutions from Ackermann's abstract nonlinear superposition principle \cite[Theorem~3.4]{Ackermann}. Its applications in \cite{Ackermann} assume a positive, superquadratic nonlinearity, but the abstract principle does not, and it applies to the competing-power functional $J_{\lambda,V}$ (Proposition~\ref{prop:gluing}). For a nondegenerate critical point, the superposition is a perturbation argument in the spirit of Angenent's shadowing lemma \cite{Angenent}.

Theorem~\ref{thm:monotone} is proved in Section~\ref{sec:small}. Its main ingredient is a quantitative form, for power nonlinearities, of the pointwise inequality behind the key estimate of Szulkin and Weth \cite[Lemma~2.2 and Proposition~2.3]{SW}; we derive it from \cite[Lemma~3.1]{Bcurl}. It shows that, for small $\lambda$, every point $u$ of the Nehari--Pankov manifold of $J_{\lambda,V}$ is the unique global maximum of $J_{\lambda,V}$ on the half-space $\{tu+v:t\geq0,\ v\in E_V^-\}$, although the nonlinearity is not monotone in the sense of \cite{SW}. This is the key hypothesis of the abstract Nehari--Pankov theorem of \cite[Theorem~2.1]{Bcurl}, a variant of a result of Bartsch and Mederski \cite{BM15,BM17}, which together with the compactness argument of \cite{Bsmall} yields \eqref{eq:minimaxsmall}. In \cite{Bcurl} this theorem is applied to curl--curl problems in bounded domains, where the key inequality is verified by different arguments that use the boundedness of the domain.

Generic nondegeneracy with respect to perturbations of coefficients is classical; see Uhlenbeck \cite{Uhlenbeck} and Saut and Temam \cite{ST}. We adapt the transversality argument of \cite{ST} to periodic perturbations of the potential. The pairing of a kernel element $\psi$ with a perturbation $H$ is $\intR Hv\psi\,dx$. For periodic $H$ it only sees the periodization of $v\psi$, which might vanish for a fixed period even though $v\psi\not\equiv0$. We obtain a uniform lower bound for the $L^1$ norm of this periodization by enlarging the period. Larger period cells are also used in the study of edges of spectral gaps of linear periodic operators; see Parnovski and Shterenberg \cite{ParSh}.

Section~\ref{sec:prelim} collects facts on the spectral splitting, power nonlinearities, the defocusing equation and dilations. Section~\ref{sec:ground} deals with critical points of $\Phi_W$ at the level $d_W$ and their dependence on $W$. Section~\ref{sec:transversal} proves Theorem~\ref{thm:perturb}. Section~\ref{sec:continuation} constructs negative-energy solutions for large $\lambda$, Section~\ref{sec:gluing} constructs multibump solutions, and Section~\ref{sec:completion} completes the proofs of Theorems~\ref{thm:open} and~\ref{thm:conditional}. Section~\ref{sec:small} proves Theorem~\ref{thm:monotone}.

Throughout the paper we use the following notation.
\begin{itemize}[leftmargin=*]
\item $E:=H^1(\RN)$ with its standard norm $\norm{\cdot}$, $E^*:=H^{-1}(\RN)$ with the dual norm $\norm{\cdot}_*$, and $\dual{\cdot}{\cdot}$ is the duality pairing. $\Lin(X,Y)$ is the space of bounded linear operators, $\Lin(X):=\Lin(X,X)$.
\item $|u|_r=\norm{u}_{L^r(\RN)}$; $B_R(x)\subset\RN$ is the open ball, $B_R:=B_R(0)$. In the parameter space $\R^s$ we write $B_\rho=\{a\in\R^s:|a|<\rho\}$.
\item $T_ku(x):=u(x-k)$ for $k\in\RN$.
\item For $W\in L^\infty(\RN)$, we put $W^\pm:=\max\{\pm W,0\}$,
\[
 Q_W(u,h):=\intR(\nabla u\cdot\nabla h+Wuh)\,dx,\qquad Q_W(u):=Q_W(u,u),
\]
and $L_W$ also denotes the operator $E\to E^*$ given by $\dual{L_Wu}{h}=Q_W(u,h)$.
\item For $2<r<2^*$, we put $f_r(t):=|t|^{r-2}t$, and $M_r(u)\in\Lin(E,E^*)$ is multiplication by $|u|^{r-2}$.
\item $C,c$ denote positive constants whose value may change from line to line. Passing to a subsequence, we keep the same index.
\end{itemize}

\section{Preliminaries}\label{sec:prelim}

Let $W\in L^\infty(\RN)$ be such that $0\notin\sigma(L_W)$, and let $\delta_W>0$ be the distance from $0$ to $\sigma(L_W)$. We denote by $P_W^-$ and $P_W^+=\id-P_W^-$ the spectral projections of the self-adjoint operator $L_W$ in $L^2(\RN)$ corresponding to $(-\infty,0)$ and $(0,\infty)$, respectively. They commute with $|L_W|^{1/2}$ and therefore map the form domain $E=H^1(\RN)$ of $L_W$ into itself. We set $E_W^\pm:=P_W^\pm E$ and equip $E$ with the scalar product and norm
\[
 \dual{u}{h}_W:=\bigl(|L_W|^{1/2}u,|L_W|^{1/2}h\bigr)_{L^2},\qquad
 \norm{u}_W:=\bigl||L_W|^{1/2}u\bigr|_2 .
\]
The following facts are standard; see \cite[Section~2]{Pankov} and also \cite{KS,SW}. The decomposition
\begin{equation}\label{eq:splitting}
 E=E_W^+\oplus E_W^-,\qquad
 Q_W(u)=\norm{P_W^+u}_W^2-\norm{P_W^-u}_W^2,\qquad Q_W(P_W^+u,P_W^-u)=0,
\end{equation}
is orthogonal both in $L^2(\RN)$ and with respect to $\dual{\cdot}{\cdot}_W$, and $\norm{\cdot}_W$ is equivalent to $\norm{\cdot}$, with constants depending only on an upper bound for $|W|_\infty$ and a lower bound for $\delta_W$ \cite[Section~2]{Pankov}. Under the Riesz identification of $E^*$ with $(E,\dual{\cdot}{\cdot}_W)$, the operator $L_W\colon E\to E^*$ is represented by $P_W^+-P_W^-$; in particular, it is an isomorphism. If $W$ is $\ell\ZN$-periodic and $k\in\ell\ZN$, then $T_k$ commutes with $L_W$ and $P_W^\pm$ and is an isometry of $E$, of $(E,\norm{\cdot}_W)$ and of $E^*$. Finally, $T_{k_n}u\rightharpoonup0$ in $E$ whenever $u\in E$ and $|k_n|\to\infty$.

We need the dependence of these objects on the potential.

\begin{lemma}\label{lem:splitting}
Let $W_0\in L^\infty(\RN)$ with $0\notin\sigma(L_{W_0})$. There are $r_0>0$ and $C\geq1$ such that the following holds for every $W\in L^\infty(\RN)$ with $|W-W_0|_\infty<r_0$.
\begin{enumerate}[label=\textup{(\alph*)}]
\item $0\notin\sigma(L_W)$, $\delta_W\geq\delta_{W_0}/2$, and
\begin{equation}\label{eq:uniform}
 \begin{gathered}
 C^{-1}\norm{u}\leq\norm{u}_W\leq C\norm{u}\quad(u\in E),\qquad
 \norm{L_W^{-1}}_{\Lin(E^*,E)}\leq C,\\
 \norm{P_W^\pm-P_{W_0}^\pm}_{\Lin(E)}\leq C|W-W_0|_\infty.
 \end{gathered}
\end{equation}
\item If $\sigma(L_{W_0})\cap(-\infty,0)\ne\emptyset$, then also $\sigma(L_W)\cap(-\infty,0)\ne\emptyset$ (after decreasing $r_0$). In particular, $\calV_\ell$ is open in $\Lper{\ell}$ for every $\ell\in\N$.
\end{enumerate}
\end{lemma}

\begin{proof}
(a) Since $L_W=L_{W_0}+(W-W_0)$ is a bounded self-adjoint perturbation of $L_{W_0}$, the spectrum $\sigma(L_W)$ lies in the closed $|W-W_0|_\infty$-neighbourhood of $\sigma(L_{W_0})$ \cite[Theorem~V.4.10]{Kato}. Hence $\delta_W\geq\delta_{W_0}/2$ if $r_0\leq\delta_{W_0}/2$, and the first two bounds in \eqref{eq:uniform} follow from the facts recalled above. The estimate for the projections is a consequence of the Riesz formula; since we need it in $\Lin(E)$ rather than in $\Lin(L^2(\RN))$, we sketch the argument. Let $\Gamma\subset\C$ be the boundary of a rectangle that meets $\R$ only at $-|W_0|_\infty-r_0-1$ and at $0$. For $|W-W_0|_\infty<r_0$, $\Gamma$ lies in the resolvent set of $L_W$ and encloses exactly $\sigma(L_W)\cap(-\infty,0)$, and on the complexification of $E$ the Riesz formula and the resolvent identity give \cite[Sections~III.6 and~V.4]{Kato}
\[
 P_W^--P_{W_0}^-=
 \frac1{2\pi i}\int_\Gamma
 (z-L_W)^{-1}(W-W_0)(z-L_{W_0})^{-1}\,dz .
\]
Observe that $(z-L_{W_0})^{-1}$ is bounded from $E^*$ to $E$ uniformly for $z\in\Gamma$, and a Neumann series gives the same for $(z-L_W)^{-1}$ after decreasing $r_0$. Since multiplication by $W-W_0$ has norm at most $|W-W_0|_\infty$ from $E$ to $E^*$, the bound for $P_W^-$ follows, and $P_W^+=\id-P_W^-$.

(b) $\sigma(L_W)\cap(-\infty,0)\ne\emptyset$ if and only if $Q_W(u)<0$ for some $u\in E$, and this property is stable under small perturbations of $W$ in $L^\infty(\RN)$. Together with (a) this shows that $\calV_\ell$ is open.
\end{proof}

\begin{remark}\label{rem:gaps}
The class $\calV$ is nonempty in every dimension. Let $Q=(0,1)^N$, let $D$ be a connected smooth domain with $\overline D\subset Q$, and let $P_M$ be the $\ZN$-periodic extension of $M\mathbf 1_{Q\setminus D}$. As $M\to\infty$, the operator $-\Delta+P_M$ converges in the norm resolvent sense to the Dirichlet Laplacian on $\bigcup_{k\in\ZN}(D+k)$, whose spectrum is the set of Dirichlet eigenvalues of $D$; consequently gaps open in $\sigma(-\Delta+P_M)$ for large $M$, in particular between the first and the second band. See Hempel and Herbst \cite{HH} and the survey of Hempel and Post \cite{HP}; see also \cite[Section~6.1.4]{Kuchment}. If $(\alpha,\beta)$ is such a gap, then $V:=P_M-(\alpha+\beta)/2\in\calV$.
\end{remark}

Next we collect the properties of power nonlinearities that we need.

\begin{lemma}\label{lem:powers}
Let $2<r<2^*$.
\begin{enumerate}[label=\textup{(\alph*)}]
\item The map $f_r\colon E\to E^*$ is of class $C^1$ with $f_r'(u)=(r-1)M_r(u)$, and
\begin{equation}\label{eq:nemybound}
 \norm{f_r(u)}_*\leq C_r|u|_r^{r-1},\qquad
 \norm{M_r(u)}_{\Lin(E,E^*)}\leq C_r|u|_r^{r-2}.
\end{equation}
\item For every $u\in E$, the operator $M_r(u)\colon E\to E^*$ is compact.
\item For every $R>0$ there is $C_R$ such that
\[
 \norm{M_r(u)-M_r(w)}_{\Lin(E,E^*)}\leq C_R\norm{u-w}^{\min\{1,r-2\}}
 \qquad\text{for }\norm{u},\norm{w}\leq R.
\]
\end{enumerate}
Consequently, $J_{\lambda,W}$, $\Phi_W$ and the functionals $I_{\eps,W}$ of Section~\ref{sec:continuation} are of class $C^2$ on $E$, and their second derivatives are uniformly H\"older continuous on bounded sets. If $0\notin\sigma(L_W)$, the second derivative of each of these functionals at any point is a compact symmetric perturbation of $L_W$ or of $-L_W$; hence it is Fredholm of index zero, and $g\in E^*$ lies in its range if and only if $\dual{g}{\psi}=0$ for all $\psi$ in its kernel.
\end{lemma}

\begin{proof}
Part (a) and \eqref{eq:nemybound} follow from H\"older's inequality and the Sobolev embedding $E\hookrightarrow L^r(\RN)$.
(b) Let $h_n\rightharpoonup0$ in $E$. Then $h_n\to0$ in $L^r(B_R)$ for every $R>0$, and for $\norm{z}\leq1$
\[
 \left|\intR |u|^{r-2}h_nz\,dx\right|
 \leq C|u|_r^{r-2}|h_n|_{L^r(B_R)}
       +C|u|_{L^r(\RN\setminus B_R)}^{r-2}\sup_n\norm{h_n}.
\]
Letting first $n\to\infty$ and then $R\to\infty$ gives $M_r(u)h_n\to0$ in $E^*$.
(c) Apply H\"older's inequality in $L^{r/(r-2)}$ and the elementary inequality $\bigl||a|^\alpha-|b|^\alpha\bigr|\leq|a-b|^\alpha$ for $0<\alpha\leq1$, respectively $\bigl||a|^\alpha-|b|^\alpha\bigr|\leq C_\alpha(|a|+|b|)^{\alpha-1}|a-b|$ for $\alpha>1$, with $\alpha=r-2$.
The final statements follow from (a)--(c), the fact that $L_W\colon E\to E^*$ is an isomorphism (Section~\ref{sec:prelim}), and the symmetry of the second derivatives.
\end{proof}

For solutions of the defocusing equation we use the following regularity properties.

\begin{lemma}\label{lem:regularity}
Let $W\in L^\infty(\RN)$ and let $v\ne0$ solve $L_Wv+f_q(v)=0$. Then
\begin{equation}\label{eq:linfty}
 |v|_\infty\leq |W^-|_\infty^{1/(q-2)},
\end{equation}
and $v\in W^{2,r}_{\rm loc}(\RN)$ for every $r<\infty$; in particular, $v$ is continuous. If $0\ne\psi\in\ker A_{W,v}$, where $A_{W,v}:=L_W+(q-1)M_q(v)$, then $\psi$ is continuous, $v\psi\in L^1(\RN)$ and $v\psi\not\equiv0$.
\end{lemma}

\begin{proof}
Testing the equation with $v$ gives $Q_W(v)=-|v|_q^q<0$, so $b:=|W^-|_\infty>0$. Put $s_0:=b^{1/(q-2)}$ and $\varphi:=(v-s_0)^+\in E$. Testing the equation with $\varphi$ and using $W+v^{q-2}\geq-b+s_0^{q-2}=0$ on $\{v>s_0\}$, we get
\[
 0=\intR|\nabla \varphi|^2\,dx+
   \int_{\{v>s_0\}}(W+v^{q-2})v\varphi\,dx\geq\intR|\nabla \varphi|^2\,dx .
\]
Thus $\varphi$ is constant, hence $\varphi=0$. The same argument applied to $-v$ proves \eqref{eq:linfty}.
Now $-\Delta v=-(W+|v|^{q-2})v\in L^\infty(\RN)$, and interior elliptic estimates \cite[Theorem~8.8 and Lemma~9.16]{GT} give $v\in W^{2,r}_{\rm loc}(\RN)$ for all $r<\infty$. The same estimates apply to $\psi$, which solves $-\Delta\psi+\bigl(W+(q-1)|v|^{q-2}\bigr)\psi=0$ with a bounded coefficient. In particular, $v$ and $\psi$ are continuous.
If $v\psi\equiv0$, then, since $\psi\ne0$ is continuous, $v$ vanishes on a nonempty open ball. Since $v$ solves $-\Delta v+cv=0$ with $c:=W+|v|^{q-2}\in L^\infty(\RN)$, the unique continuation property \cite{JK} gives $v\equiv0$, a contradiction. Finally, $|v\psi|_1\leq|v|_2|\psi|_2$.
\end{proof}

Finally, we use the following scaling twice, namely to transfer results from $\ZN$-periodic to $\ell\ZN$-periodic potentials, and to restore the unit period in Theorem~\ref{thm:perturb}.

\begin{lemma}\label{lem:dilation}
Let $\ell\in\N$ and $W\in\Lper{\ell}$. Define
\[
 W_*(x):=\ell^2W(\ell x),\qquad (Sv)(x):=\ell^{2/(q-2)}v(\ell x),\qquad
 (D_\ell f)(x):=\ell^{N/2}f(\ell x).
\]
Then $W_*\in L^\infty_{\rm per}(\RN)$, the maps $S$ and $D_\ell$ are linear isomorphisms of $E$, and $D_\ell$ extends to an isomorphism of $E^*$. Moreover, the following assertions hold.
\begin{enumerate}[label=\textup{(\alph*)}]
\item $L_{W_*}D_\ell=\ell^2D_\ell L_W$ and $\sigma(L_{W_*})=\ell^2\sigma(L_W)$; in particular, $W\in\calV_\ell$ if and only if $W_*\in\calV$, and then $S E_W^\pm=E_{W_*}^\pm$;
\item $\Phi_{W_*}(Sv)=\ell^{\kappa}\Phi_W(v)$ for $v\in E$, where $\kappa:=2+\frac4{q-2}-N$; hence $S$ maps the nontrivial critical points of $\Phi_W$ bijectively onto those of $\Phi_{W_*}$, $d_{W_*}=\ell^\kappa d_W$ and $S\calG_W=\calG_{W_*}$;
\item $A_{W_*,Sv}D_\ell=\ell^2D_\ell A_{W,v}$ for every $v\in E$; in particular, a solution $v$ of $L_Wv+f_q(v)=0$ is nondegenerate if and only if $Sv$ is.
\end{enumerate}
\end{lemma}

\begin{proof}
All identities follow by direct computation (in the weak form). Note that $S=\ell^{2/(q-2)-N/2}D_\ell$, that $D_\ell$ is unitary on $L^2(\RN)$, and that $|Sv|^{q-2}(x)=\ell^2|v(\ell x)|^{q-2}$; moreover, each of the three terms of $\Phi_{W_*}(Sv)$ equals $\ell^{\kappa}$ times the corresponding term of $\Phi_W(v)$. Since $D_\ell L_WD_\ell^{-1}=\ell^{-2}L_{W_*}$, the spectral projections onto the positive and negative spectral subspaces correspond under $D_\ell$, and hence under $S$.
\end{proof}

\section{The defocusing problem}\label{sec:ground}

Let $\ell\in\N$ and $W\in\calV_\ell$. We use the generalized Nehari manifold (Nehari--Pankov manifold)
\begin{equation}\label{eq:constraint}
 \calM_W:=\{u\in E\setminus E_W^+:\Phi'_W(u)u=0,
            \ \Phi'_W(u)y=0\text{ for all }y\in E_W^+\}
\end{equation}
and, for $e\in E\setminus E_W^+$, the half-space
\[
 \Ehat^+_W(e):=\{te+y:t\geq0,\ y\in E_W^+\}.
\]
Note that $\Ehat^+_W(e)=\Ehat^+_W(P_W^-e)$ and $P_W^-e\ne0$. Every nontrivial critical point of $\Phi_W$ belongs to $\calM_W$, because $\Phi'_W(y)y=-Q_W(y)-|y|_q^q<0$ for $0\ne y\in E_W^+$.

\begin{proposition}\label{prop:ground}
Let $\ell\in\N$ and $W\in\calV_\ell$. Then the following assertions hold.
\begin{enumerate}[label=\textup{(\alph*)}]
\item $d_W>0$ and $\calG_W\ne\emptyset$;
\item every $u\in\calM_W$ is the unique global maximizer of $\Phi_W$ on $\Ehat^+_W(u)$;
\item for every $e\in E\setminus E_W^+$ the set $\Ehat^+_W(e)\cap\calM_W$ consists of exactly one point $\widehat u_W(e)$, which is the unique global maximizer of $\Phi_W$ on $\Ehat^+_W(e)$;
\item $d_W$ has the minimax characterization
\begin{equation}\label{eq:minimax}
 d_W=\inf_{u\in\calM_W}\Phi_W(u)
     =\inf_{e\in E_W^-\setminus\{0\}}
          \max_{u\in\Ehat^+_W(e)}\Phi_W(u).
\end{equation}
\end{enumerate}
\end{proposition}

Proposition~\ref{prop:ground} is known. For $\ell=1$, it is the case of the nonlinearity $-f_q$ in Szulkin and Weth \cite{SW}; see \cite[Theorem~4.1]{SW}, which treats the equation with $f$ replaced by $-f$ and interchanges the roles of the positive and negative spectral subspaces, together with \cite[Proposition~2.3, Lemma~2.6 and (1.7)]{SW}. The function $f_q$ satisfies the hypotheses (S2)--(S5) of \cite{SW}, since it has subcritical growth, $f_q(t)=o(t)$ as $t\to0$, $|t|^q/(qt^2)\to\infty$ as $|t|\to\infty$, and $t\mapsto f_q(t)/|t|$ is strictly increasing on $(-\infty,0)$ and on $(0,\infty)$. In \cite{SW} the potential is assumed to be continuous, but this is used only through the spectral splitting of Section~\ref{sec:prelim}, and the arguments apply to $W\in L^\infty_{\rm per}(\RN)$. For bounded measurable periodic potentials, existence of minimizers of the corresponding functional over its nontrivial critical points for both signs of the nonlinearity is also proved in \cite[Theorem~8]{Pankov}.
For $\ell>1$, apply the case $\ell=1$ to $W_*$ and use Lemma~\ref{lem:dilation}. Indeed, $S$ is a linear isomorphism with $SE_W^\pm=E_{W_*}^\pm$ and $\Phi_{W_*}\circ S=\ell^\kappa\Phi_W$, so it maps $\calM_W$ onto $\calM_{W_*}$ and $\Ehat^+_W(e)$ onto $\Ehat^+_{W_*}(Se)$.

We record two a priori bounds. Let $W\in\calV_\ell$ with $\norm{L_W^{-1}}_{\Lin(E^*,E)}\leq C_0$, and let $v$ be a nontrivial critical point of $\Phi_W$. Then $L_Wv=-f_q(v)$, so \eqref{eq:nemybound} and the Sobolev inequality give
\begin{equation}\label{eq:criticalbounds}
 \norm{v}\leq C_0C_q|v|_q^{q-1},\qquad |v|_q\geq c_0>0,
\end{equation}
where $c_0$ depends only on $C_0$, $q$ and $N$.

The next proposition is the continuity property of $d_W$ and $\calG_W$ with respect to the potential that is needed in Section~\ref{sec:transversal}.

\begin{proposition}\label{prop:parametercompact}
Let $V\in\calV$ and $\ell\in\N$. Suppose that $W_n\in\Lper{\ell}$, $|W_n-V|_\infty\to0$ and $v_n\in\calG_{W_n}$. Then
\begin{equation}\label{eq:parametercompact}
 d_{W_n}\to d_V,\qquad \dist_E(v_n,\calG_V)\to0.
\end{equation}
Moreover, after passing to a subsequence, there are $k_n\in\ell\ZN$ such that $T_{-k_n}v_n$ converges in $E$ to an element of $\calG_V$.
\end{proposition}

\begin{proof}
By Lemma~\ref{lem:splitting}, $W_n\in\calV_\ell$ for large $n$, and the constants in \eqref{eq:uniform} are uniform in $n$. It suffices to prove the assertions for a subsequence of an arbitrary subsequence.

We first show that $\limsup_n d_{W_n}\leq d_V$.
Fix $v\in\calG_V$ and put $e:=P_V^-v$. Then $e\ne0$, since $v\in\calM_V$. Let $e_n:=P_{W_n}^-e$; by \eqref{eq:uniform}, $e_n\to e$ in $E$. For large $n$ let
\[
 u_n:=\widehat u_{W_n}(e_n)=t_ne_n+y_n,\qquad t_n\geq0,\quad y_n\in E_{W_n}^+ .
\]
Since $Q_{W_n}(e_n,y)=0$ for $y\in E_{W_n}^+$, the uniform norm equivalence gives constants $c_1,c_2,C_1>0$, independent of $n$, such that
\begin{align}
 \Phi_{W_n}(u_n)&\geq\max_{\tau\geq0}\Phi_{W_n}(\tau e_n)\geq c_1,\label{eq:comparisonpositive}\\
 \Phi_{W_n}(te_n+y)&\leq C_1t^2-c_2\norm{y}^2
                         -\frac1q|te_n+y|_q^q
 \qquad(t\geq0,\ y\in E_{W_n}^+).\label{eq:comparisonbound}
\end{align}
We claim that $(u_n)$ is bounded. By \eqref{eq:comparisonpositive}--\eqref{eq:comparisonbound}, $\norm{y_n}\leq Ct_n$, so otherwise $t_n\to\infty$ along a subsequence. Then $z_n:=y_n/t_n$ is bounded, and $z_n\rightharpoonup z$ in $E$ along a further subsequence. Since $P_V^-z_n=(P_V^--P_{W_n}^-)z_n\to0$, we have $z\in E_V^+$, hence $e+z\ne0$. By local compactness and Fatou's lemma, $\liminf_n|e_n+z_n|_q^q\geq|e+z|_q^q>0$. But \eqref{eq:comparisonpositive}--\eqref{eq:comparisonbound} give
\[
 0<\frac{\Phi_{W_n}(u_n)}{t_n^2}
 \leq C_1-\frac{t_n^{q-2}}q|e_n+z_n|_q^q\longrightarrow-\infty,
\]
a contradiction.

Pass to a subsequence along which $\Phi_{W_n}(u_n)$ converges to its upper limit, $t_n\to t\geq0$, $y_n\rightharpoonup y$ in $E$ and $y_n\to y$ a.e. As before, $y\in E_V^+$, and $\norm{y_n-P_V^+y_n}=\norm{(P_{W_n}^+-P_V^+)y_n}\to0$. Hence
\[
 Q_{W_n}(y_n)=Q_V(P_V^+y_n)+o(1)=\norm{P_V^+y_n}_V^2+o(1),
 \qquad \liminf_n Q_{W_n}(y_n)\geq\norm{y}_V^2=Q_V(y),
\]
by weak lower semicontinuity. Using also $Q_{W_n}(e_n)\to Q_V(e)$, $Q_V(e,y)=0$ and Fatou's lemma, we obtain
\begin{equation}\label{eq:limsupd}
 \limsup_n\Phi_{W_n}(u_n)
 \leq-\frac{t^2}{2}Q_V(e)-\frac12Q_V(y)-\frac1q|te+y|_q^q
 =\Phi_V(te+y)\leq\max_{\Ehat^+_V(e)}\Phi_V=\Phi_V(v)=d_V .
\end{equation}
Here we used that $v=e+P_V^+v\in\Ehat^+_V(e)\cap\calM_V$, so that $v=\widehat u_V(e)$ by Proposition~\ref{prop:ground}(c). Since $d_{W_n}\leq\Phi_{W_n}(u_n)$ by \eqref{eq:minimax}, we obtain $\limsup_n d_{W_n}\leq d_V$.

By \eqref{eq:auxcritical}, \eqref{eq:criticalbounds} and this bound, $d_{W_n}=\betaq|v_n|_q^q$ is bounded, $(v_n)$ is bounded in $E$, and $|v_n|_q\geq c_0>0$.

We now show that, up to translations, a subsequence of $(v_n)$ converges.
By Lions' lemma \cite[Lemma~I.1]{Lions}, \cite[Lemma~1.21]{Willem}, the sequence $(v_n)$ does not vanish, that is, there are $\eta>0$ and $x_n\in\RN$ with $\int_{B_1(x_n)}v_n^2\,dx\geq\eta$ along a subsequence. Choose $k_n\in\ell\ZN$ with $|x_n-k_n|\leq\ell\sqrt N$ and put $\widetilde v_n:=T_{-k_n}v_n$. After passing to a subsequence,
\[
 \widetilde v_n\rightharpoonup v_0\text{ in }E,
 \qquad \widetilde v_n\to v_0\text{ in }L^2_{\rm loc}(\RN)\cap L^q_{\rm loc}(\RN)\text{ and a.e.},
 \qquad v_0\ne0 .
\]
Since $W_n$ and $V$ are $\ell\ZN$-periodic, $\widetilde v_n\in\calG_{W_n}$ and
\[
 L_V\widetilde v_n+f_q(\widetilde v_n)=(V-W_n)\widetilde v_n\to0\quad\text{in }E^*.
\]
Testing with $\varphi\in C_c^\infty(\RN)$ and passing to the limit shows that $v_0$ solves \eqref{eq:defocusing}. By \eqref{eq:auxcritical}, Fatou's lemma and the inequality $\limsup_n d_{W_n}\leq d_V$,
\[
 d_V\leq\betaq|v_0|_q^q\leq\liminf_n\betaq|\widetilde v_n|_q^q=\liminf_n d_{W_n}
 \leq\limsup_n d_{W_n}\leq d_V .
\]
Thus $v_0\in\calG_V$, $d_{W_n}\to d_V$ and $|\widetilde v_n|_q\to|v_0|_q$. The Brezis--Lieb lemma \cite[Theorem~1]{BL} gives $\widetilde v_n\to v_0$ in $L^q(\RN)$, so $f_q(\widetilde v_n)\to f_q(v_0)$ in $L^{q/(q-1)}(\RN)\hookrightarrow E^*$, and
\[
 L_V(\widetilde v_n-v_0)
 =-f_q(\widetilde v_n)+f_q(v_0)+(V-W_n)\widetilde v_n\to0
 \quad\text{in }E^* .
\]
Since $L_V\colon E\to E^*$ is an isomorphism, $\widetilde v_n\to v_0$ in $E$. Finally, $T_{k_n}v_0\in\calG_V$ because $k_n\in\ZN$, and
\[
 \dist_E(v_n,\calG_V)\leq\norm{v_n-T_{k_n}v_0}=\norm{\widetilde v_n-v_0}\to0. \qedhere
\]
\end{proof}

Taking $W_n=V$ and $\ell=1$ in Proposition~\ref{prop:parametercompact}, we recover the compactness of $\calG_V$ modulo $\ZN$-translations; for fixed potentials this also follows from the splitting of Palais--Smale sequences \cite{KS}, \cite[Theorem~7]{Pankov}. We need it in the following form.

\begin{lemma}\label{lem:representatives}
Let $V\in\calV$. There is a compact set $\calC\subset\calG_V$ such that
\begin{equation}\label{eq:compactreps}
 \calG_V=\bigcup_{k\in\ZN}T_k\calC.
\end{equation}
\end{lemma}

\begin{proof}
Put $R:=\sqrt N$, so that the balls $B_R(k)$, $k\in\ZN$, cover $\RN$. There is $\eta>0$ such that every $v\in\calG_V$ satisfies $\int_{B_R(k)}v^2\,dx\geq\eta$ for some $k\in\ZN$. Otherwise, there would be $v_n\in\calG_V$ with $\sup_k\int_{B_R(k)}v_n^2\,dx\to0$, and Lions' lemma would give $|v_n|_q\to0$, contradicting \eqref{eq:criticalbounds}. Let
\[
 \calC:=\Bigl\{v\in\calG_V:\int_{B_R}v^2\,dx\geq\eta\Bigr\}.
\]
Then \eqref{eq:compactreps} holds. The set $\calC$ is closed, because $\calG_V$ is closed in $E$ (recall $\Phi_V(0)=0<d_V$). Let $v_n\in\calC$. By Proposition~\ref{prop:parametercompact} with $W_n=V$, after passing to a subsequence $v_n=T_{k_n}v+o(1)$ in $E$ with $v\in\calG_V$, $k_n\in\ZN$. If $|k_n|\to\infty$ along a subsequence, then $\int_{B_R}v_n^2\,dx\to0$, which is impossible. Hence a subsequence of $(k_n)$ is constant, and $(v_n)$ has a convergent subsequence.
\end{proof}

\section{Nondegeneracy after a periodic perturbation}\label{sec:transversal}

In this section we fix $V\in\calV$ and prove Theorem~\ref{thm:perturb}. The period $\ell$ will be chosen uniformly over $\calG_V$.

We begin with a periodization. For $\ell\in\N$ let $\Omega_\ell:=(-\ell/2,\ell/2)^N$. For $h\in L^1(\RN)$ define the periodization
\begin{equation}\label{eq:periodization}
 \calP_\ell h(x):=\sum_{k\in\ZN}h(x+\ell k),\qquad x\in\Omega_\ell .
\end{equation}
The series converges absolutely a.e.\ and in $L^1(\Omega_\ell)$, since $\int_{\Omega_\ell}\sum_k|h(x+\ell k)|\,dx=|h|_1$. For $H\in\Lper{\ell}$, Fubini's theorem gives
\begin{equation}\label{eq:periodpair}
 \intR Hh\,dx=\int_{\Omega_\ell}H\,\calP_\ell h\,dx.
\end{equation}
Since smooth $\ell\ZN$-periodic functions separate the elements of $L^1$ of the torus $\RN/\ell\ZN$, we obtain the following lemma.

\begin{lemma}\label{lem:annihilator}
For $h\in L^1(\RN)$ and $\ell\in\N$, one has $\intR Hh\,dx=0$ for all smooth $H\in\Lper{\ell}$ if and only if $\calP_\ell h=0$ a.e.\ in $\Omega_\ell$.
\end{lemma}

We apply this to $h=v\psi$ with $v\in\calG_V$ and $\psi\in\ker A_{V,v}$. Lemma~\ref{lem:regularity} gives $v\psi\not\equiv0$ whenever $\psi\ne0$, but this does not exclude $\calP_\ell(v\psi)=0$ for a fixed $\ell$. We choose $\ell$ as follows.

\begin{lemma}\label{lem:kernelcompact}
Let $\calC$ be the compact set of Lemma~\ref{lem:representatives}. The set
\begin{equation}\label{eq:kernelset}
 \calZ:=\{(v,\psi)\in E\times E:v\in\calC,\ A_{V,v}\psi=0,
                                      \ \norm{\psi}=1\}
\end{equation}
is compact in $E\times E$. If $\calZ\ne\emptyset$, then
\begin{equation}\label{eq:gamma}
 \gamma:=\min_{(v,\psi)\in\calZ}|v\psi|_1>0
 \qquad\text{and}\qquad
 \sup_{(v,\psi)\in\calZ}
       \int_{\RN\setminus B_R}|v\psi|\,dx\longrightarrow0
       \quad(R\to\infty).
\end{equation}
\end{lemma}

\begin{proof}
Let $(v_n,\psi_n)\in\calZ$. After passing to a subsequence, $v_n\to v\in\calC$ in $E$ and $\psi_n\rightharpoonup\psi$ in $E$. By Lemma~\ref{lem:powers}(b),(c),
\[
 M_q(v_n)\psi_n-M_q(v)\psi
 =[M_q(v_n)-M_q(v)]\psi_n+M_q(v)(\psi_n-\psi)\to0
 \quad\text{in }E^* .
\]
Since $\psi_n=-(q-1)L_V^{-1}M_q(v_n)\psi_n$, it follows that $\psi_n\to\psi$ in $E$. Thus $\norm{\psi}=1$ and $A_{V,v}\psi=0$, so $\calZ$ is compact.
The map $(v,\psi)\mapsto v\psi$ is continuous from $E\times E$ to $L^1(\RN)$, since $|v\psi-w\varphi|_1\leq|v-w|_2|\psi|_2+|w|_2|\psi-\varphi|_2$. Hence the image of $\calZ$ is compact in $L^1(\RN)$, and by Lemma~\ref{lem:regularity} it does not contain $0$; this gives $\gamma>0$. Compact subsets of $L^1(\RN)$ have uniformly small tails (cover the set by finitely many small balls in $L^1$), which is the second assertion.
\end{proof}

\begin{lemma}\label{lem:periodlower}
If $\calZ\ne\emptyset$, there is an integer $\ell\geq1$ such that
\begin{equation}\label{eq:periodlower}
 \norm{\calP_\ell(v\psi)}_{L^1(\Omega_\ell)}\geq\frac\gamma2
\end{equation}
for every $v\in\calG_V$ and every $\psi\in\ker A_{V,v}$ with $\norm{\psi}=1$.
\end{lemma}

\begin{proof}
By \eqref{eq:gamma} we may choose $\ell$ such that $\int_{\RN\setminus\Omega_\ell}|v\psi|\,dx<\gamma/4$ for all $(v,\psi)\in\calZ$. For such a pair and $h:=v\psi$, the reverse triangle inequality gives
\[
 \norm{\calP_\ell h}_{L^1(\Omega_\ell)}
 \geq\int_{\Omega_\ell}|h|\,dx
       -\sum_{k\ne0}\int_{\Omega_\ell}|h(x+\ell k)|\,dx
 =|h|_1-2\int_{\RN\setminus\Omega_\ell}|h|\,dx
 \geq\frac\gamma2 .
\]
For general $v\in\calG_V$ write $v=T_j\bar v$ with $\bar v\in\calC$ and $j\in\ZN$. Since $V$ is $\ZN$-periodic, $T_{-j}\psi\in\ker A_{V,\bar v}$ and $\norm{T_{-j}\psi}=1$. Periodization commutes with translations, and the $L^1$ norm of an $\ell\ZN$-periodic function over a period cell is translation invariant. Hence the estimate holds for $v\psi$ as well.
\end{proof}

Next we choose finitely many perturbation directions. For smooth $H_1,\dots,H_s\in\Lper{\ell}$ and $a\in\R^s$ put
\begin{equation}\label{eq:Ffinite}
 V_a:=V+\sum_{j=1}^s a_jH_j,
 \qquad F(a,v):=L_{V_a}v+f_q(v),\qquad F\colon\R^s\times E\to E^* .
\end{equation}
The map $F$ is of class $C^1$, $F(a,v)=0$ if and only if $v$ is a critical point of $\Phi_{V_a}$, and
\begin{equation}\label{eq:finiteD}
 DF(a,v)[b,h]=A_{V_a,v}h+\sum_{j=1}^s b_jH_jv,\qquad D_vF(a,v)=A_{V_a,v}.
\end{equation}

\begin{lemma}\label{lem:directions}
There exist $\ell\in\N$, smooth real functions $H_1,\ldots,H_s\in\Lper{\ell}$, $\rho>0$ and an open $\ell\ZN$-invariant set $\calU\subset E\setminus\{0\}$ containing $\calG_V$ with the following properties.
\begin{enumerate}[label=\textup{(\roman*)}]
\item $V_a\in\calV_\ell$ and $\norm{L_{V_a}^{-1}}_{\Lin(E^*,E)}\leq C$ for all $|a|<\rho$;
\item $DF(a,v)\colon\R^s\times E\to E^*$ is surjective whenever $|a|<\rho$ and $v\in\calU$;
\item $\calG_{V_a}\subset\calU$ for all $|a|<\rho$.
\end{enumerate}
\end{lemma}

\begin{proof}
For $\ell\in\N$ the set
\[
 \calC_\ell:=\bigcup_{j\in\{0,\ldots,\ell-1\}^N}T_j\calC
\]
is compact, and $\calG_V=\bigcup_{k\in\ell\ZN}T_k\calC_\ell$ by \eqref{eq:compactreps}.

\emph{Surjectivity at $a=0$.}
If $\calZ=\emptyset$, we take $\ell=1$, $s=1$ and $H_1\equiv1$. Then $\ker A_{V,v}=\{0\}$ for $v\in\calC$, hence, by translation invariance and \eqref{eq:compactreps}, for all $v\in\calG_V$; thus $D_vF(0,v)$ is an isomorphism and $DF(0,v)$ is surjective for $v\in\calG_V$.

If $\calZ\ne\emptyset$, let $\ell$ be given by Lemma~\ref{lem:periodlower}. As in Lemma~\ref{lem:kernelcompact}, the set $\calZ_\ell$ defined by \eqref{eq:kernelset} with $\calC$ replaced by $\calC_\ell$ is compact. For each $(v,\psi)\in\calZ_\ell$, Lemmas~\ref{lem:annihilator} and~\ref{lem:periodlower} give a smooth $H\in\Lper{\ell}$ with $\intR Hv\psi\,dx\ne0$, and this persists in a neighbourhood of $(v,\psi)$ in $E\times E$. By compactness there are $H_1,\ldots,H_s$ such that
\begin{equation}\label{eq:finitetest}
 \text{for every }(v,\psi)\in\calZ_\ell
 \text{ there is }j\text{ with }\intR H_jv\psi\,dx\ne0.
\end{equation}
Let $v\in\calG_V$. By Lemma~\ref{lem:powers}, $\ran A_{V,v}$ is closed, has finite codimension, and consists of those $g\in E^*$ that annihilate $\ker A_{V,v}$. Hence $\ran DF(0,v)$ is closed, and if it were a proper subspace, there would be $0\ne\psi\in\ker A_{V,v}$ with $\intR H_jv\psi\,dx=0$ for all $j$. Write $v=T_kw$ with $w\in\calC_\ell$ and $k\in\ell\ZN$. Then $(w,T_{-k}\psi/\norm{\psi})\in\calZ_\ell$ and, by the $\ell\ZN$-periodicity of $H_j$, $\intR H_jw\,T_{-k}\psi\,dx=\intR H_jv\psi\,dx=0$ for all $j$, contradicting \eqref{eq:finitetest}. Thus $DF(0,v)$ is surjective for every $v\in\calG_V$.

\emph{Neighbourhoods.}
By Lemma~\ref{lem:powers}(c), the map $(a,v)\mapsto DF(a,v)$ is continuous into $\Lin(\R^s\times E,E^*)$, and by the open mapping theorem the surjective operators form an open subset of this space. Hence every $v\in\calC_\ell$ has a ball $B(v,r_v)\subset E$ and a number $\rho_v>0$ such that $DF(a,w)$ is surjective for $|a|<\rho_v$ and $w\in B(v,r_v)$; by \eqref{eq:criticalbounds}, $\inf\{\norm{u}:u\in\calG_V\}>0$, and we may take $r_v$ smaller than half of this infimum. Cover $\calC_\ell$ by finitely many such balls, let $\calU_0$ be their union and $\rho_1$ the minimum of the corresponding $\rho_v$, and set $\calU:=\bigcup_{k\in\ell\ZN}T_k\calU_0$. Then $\calU$ is open, $\ell\ZN$-invariant, contains $\calG_V$ and does not contain $0$. Since the potentials $V_a$ are $\ell\ZN$-periodic, $DF(a,T_kv)[b,T_kh]=T_k\bigl(DF(a,v)[b,h]\bigr)$ for $k\in\ell\ZN$, so (ii) holds for $\rho\leq\rho_1$. By Lemma~\ref{lem:splitting}, (i) holds after decreasing $\rho$.

\emph{Proof of (iii).}
Otherwise there are $a_n\to0$ and $v_n\in\calG_{V_{a_n}}\setminus\calU$. By Proposition~\ref{prop:parametercompact} with $W_n=V_{a_n}$, after passing to a subsequence there are $k_n\in\ell\ZN$ with $T_{-k_n}v_n\to v_0\in\calG_V\subset\calU$. Since $\calU$ is open, $T_{-k_n}v_n\in\calU$ for large $n$, and by invariance $v_n\in\calU$, a contradiction. Decreasing $\rho$ once more, we obtain (iii).
\end{proof}

The genericity now follows from Sard's theorem.

\begin{proposition}\label{prop:sard}
Let $\ell$, $H_1,\ldots,H_s$, $\rho$ and $\calU$ be as in Lemma~\ref{lem:directions}. For almost every $a\in B_\rho$, every critical point of $\Phi_{V_a}$ in $\calU$ is nondegenerate. In particular, for almost every $a\in B_\rho$, every element of $\calG_{V_a}$ is nondegenerate.
\end{proposition}

\begin{proof}
Let
\begin{equation}\label{eq:zeromanifold}
 \calS:=\{(a,v)\in B_\rho\times\calU:F(a,v)=0\}.
\end{equation}
For $(a,v)\in\calS$, the operator $D_vF(a,v)=A_{V_a,v}$ is Fredholm of index zero (Lemma~\ref{lem:powers}), so $DF(a,v)$, which adds $s$ dimensions to the domain, is Fredholm of index $s$. By Lemma~\ref{lem:directions}(ii) it is surjective, so $\dim\ker DF(a,v)=s$. By the implicit function theorem \cite[Chapter~4]{Deimling}, $\calS$ is a $C^1$ submanifold of $\R^s\times E$ of dimension $s$, with tangent space $\ker DF(a,v)$; it is second countable as a subspace of the separable metric space $\R^s\times E$.
Consider the projection $\pi\colon\calS\to\R^s$, $\pi(a,v)=a$, which is of class $C^1$. By \eqref{eq:finiteD},
\[
 \ker D\pi(a,v)=\{(0,h):A_{V_a,v}h=0\}.
\]
Since $\dim T_{(a,v)}\calS=s$,
\begin{equation}\label{eq:regulariff}
 D\pi(a,v)\text{ is surjective}
 \quad\Longleftrightarrow\quad \ker A_{V_a,v}=\{0\}.
\end{equation}
Sard's theorem \cite{Sard}, applied in countably many charts, shows that the set of critical values of $\pi$ has Lebesgue measure zero; since $\dim\calS=s$, $C^1$ regularity suffices. If $a\in B_\rho$ is a regular value of $\pi$, then by \eqref{eq:regulariff} every critical point of $\Phi_{V_a}$ in $\calU$ is nondegenerate. The last assertion follows from Lemma~\ref{lem:directions}(iii).
\end{proof}

\begin{proof}[Proof of Theorem~\ref{thm:perturb}]
Let $\ell$, $H_1,\ldots,H_s$ and $\rho$ be given by Lemma~\ref{lem:directions}. Then $V_a\in\calV_\ell$ for $|a|<\rho$, and by Proposition~\ref{prop:sard} all elements of $\calG_{V_a}$ are nondegenerate for almost every $a\in B_\rho$. Fix such an $a$ and $\widetilde v\in\calG_{V_a}$ (nonempty by Proposition~\ref{prop:ground}). By Lemma~\ref{lem:dilation} applied to $W=V_a$, the potential $V_*=(V_a)_*$ is $\ZN$-periodic and belongs to $\calV$, and $S\widetilde v$ is a nondegenerate nontrivial solution of $L_{V_*}v+f_q(v)=0$. Hence $V_*\in\calA_q$. Since $\calV\ne\emptyset$ (Remark~\ref{rem:gaps}), we conclude that $\calA_q\ne\emptyset$.
\end{proof}

\section{Continuation for large \texorpdfstring{$\lambda$}{lambda}}\label{sec:continuation}

As in \cite{Blarge}, we use the scaling
\begin{equation}\label{eq:scaling}
 u=\lambda^{-1/(q-2)}v,\qquad
 \eps=\eps(\lambda):=\lambda^{-(p-2)/(q-2)}.
\end{equation}
A direct computation shows that $u$ solves \eqref{eq:main} if and only if
\begin{equation}\label{eq:scaled}
 L_Vv+f_q(v)-\eps f_p(v)=0,
\end{equation}
and that
\begin{equation}\label{eq:exactscaling}
 J_{\lambda,V}(u)=\lambda^{-2/(q-2)}I_{\eps,V}(v),
 \qquad\text{where}\quad
 I_{\eps,W}(v):=\frac12Q_W(v)+\frac1q|v|_q^q-\frac\eps p|v|_p^p .
\end{equation}
Note that $I_{0,W}=-\Phi_W$ and that \eqref{eq:scaled} is the Euler--Lagrange equation of $I_{\eps,V}$.

\begin{proposition}\label{prop:continuation}
Let $V\in\calV$ and let $v_0$ be a nondegenerate nontrivial solution of \eqref{eq:defocusing}. There exist $r_V,\eps_0,c_0>0$ and a $C^1$ map
\[
 (W,\eps)\longmapsto v(W,\eps)\in E,
 \qquad W\in L^\infty(\RN),\ |W-V|_\infty<r_V,\quad |\eps|<2\eps_0,
\]
such that $v(V,0)=v_0$ and the following assertions hold for all such $(W,\eps)$.
\begin{enumerate}[label=\textup{(\alph*)}]
\item $L_Wv(W,\eps)+f_q(v(W,\eps))-\eps f_p(v(W,\eps))=0$ and $v(W,\eps)\ne0$;
\item the operator $I''_{\eps,W}(v(W,\eps))=L_W+(q-1)M_q(v(W,\eps))-\eps(p-1)M_p(v(W,\eps))$ is an isomorphism $E\to E^*$;
\item $I_{\eps,W}(v(W,\eps))\leq-c_0$ if $0\leq\eps\leq\eps_0$.
\end{enumerate}
\end{proposition}

\begin{proof}
The map $\mathcal T(W,\eps,v):=L_Wv+f_q(v)-\eps f_p(v)$ is of class $C^1$ from $L^\infty(\RN)\times\R\times E$ to $E^*$, and $D_v\mathcal T(V,0,v_0)=A_{V,v_0}$ is an isomorphism. The implicit function theorem in Banach spaces \cite[Chapter~4]{Deimling} yields the map $v(W,\eps)$ and (a). Since invertibility is an open condition and $D_v\mathcal T$ is continuous, (b) holds on a smaller neighbourhood; continuity also keeps $v(W,\eps)$ away from $0$. Finally, testing \eqref{eq:defocusing} with $v_0$ gives $Q_V(v_0)=-|v_0|_q^q$, so
\[
 I_{0,V}(v_0)=\frac12Q_V(v_0)+\frac1q|v_0|_q^q=-\betaq|v_0|_q^q<0,
\]
and (c) follows by continuity after decreasing $r_V$ and $\eps_0$.
\end{proof}

\begin{corollary}\label{cor:branch}
In the setting of Proposition~\ref{prop:continuation}, let $\lambda_V:=\eps_0^{-(q-2)/(p-2)}$. For $W\in L^\infty(\RN)$ with $|W-V|_\infty<r_V$ and $\lambda\geq\lambda_V$ put
\begin{equation}\label{eq:branch}
 u_{\lambda,W}:=\lambda^{-1/(q-2)}v\bigl(W,\eps(\lambda)\bigr).
\end{equation}
Then $u_{\lambda,W}$ is a nontrivial nondegenerate critical point of $J_{\lambda,W}$, and
\begin{equation}\label{eq:negenergy}
 -C_W\lambda^{-2/(q-2)}\leq J_{\lambda,W}(u_{\lambda,W})\leq-c_0\lambda^{-2/(q-2)}<0,
\end{equation}
where $C_W$ does not depend on $\lambda$. Moreover, the map $\lambda\mapsto J_{\lambda,W}(u_{\lambda,W})$ is continuous and strictly increasing on $[\lambda_V,\infty)$, and $J_{\lambda,W}(u_{\lambda,W})\to0$ as $\lambda\to\infty$.
Finally, \eqref{eq:branchintro} and \eqref{eq:energyintro} hold for $u_{\lambda,V}$.
\end{corollary}

\begin{proof}
We have $0<\eps(\lambda)\leq\eps_0$. By \eqref{eq:scaling}--\eqref{eq:exactscaling} and Proposition~\ref{prop:continuation}, $u_{\lambda,W}$ is a nontrivial critical point of $J_{\lambda,W}$, and $J_{\lambda,W}(u_{\lambda,W})=\lambda^{-2/(q-2)}I_{\eps,W}(v(W,\eps))$. The upper bound in \eqref{eq:negenergy} is Proposition~\ref{prop:continuation}(c); the lower bound holds because $\eps\mapsto I_{\eps,W}(v(W,\eps))$ is continuous on $[0,\eps_0]$.
For the monotonicity, put $g(\eps):=I_{\eps,W}(v(W,\eps))$. Since $I'_{\eps,W}(v(W,\eps))=0$, the chain rule gives
\[
 g'(\eps)=-\frac1p|v(W,\eps)|_p^p<0,
\]
and $g\leq-c_0<0$ on $[0,\eps_0]$. Since $\lambda\mapsto\eps(\lambda)$ is decreasing, the function $\lambda\mapsto-g(\eps(\lambda))$ is positive and decreasing, and $\lambda\mapsto\lambda^{-2/(q-2)}$ is positive and strictly decreasing. Hence $J_{\lambda,W}(u_{\lambda,W})=-\lambda^{-2/(q-2)}\bigl(-g(\eps(\lambda))\bigr)$ is strictly increasing in $\lambda$; continuity follows from the continuity of $g$. Since $\lambda|u_{\lambda,W}|^{q-2}=|v|^{q-2}$ and $|u_{\lambda,W}|^{p-2}=\eps|v|^{p-2}$ with $v=v(W,\eps)$,
\begin{equation}\label{eq:linearizationidentity}
 J''_{\lambda,W}(u_{\lambda,W})
 =L_W+(q-1)M_q(v)-\eps(p-1)M_p(v)=I''_{\eps,W}(v),
\end{equation}
which is an isomorphism by Proposition~\ref{prop:continuation}(b).
For $W=V$, differentiating the identity $\mathcal T(V,\eps,v(V,\eps))=0$ at $\eps=0$ gives
\begin{equation}\label{eq:expansion}
 v(V,\eps)=v_0+\eps A_{V,v_0}^{-1}f_p(v_0)+o(\eps)
 \quad\text{in }E,
\end{equation}
which implies \eqref{eq:branchintro}. Since $I'_{\eps,V}(v(V,\eps))=0$, the chain rule gives
\[
 \frac{d}{d\eps}I_{\eps,V}(v(V,\eps))=-\frac1p|v(V,\eps)|_p^p,
\]
and hence
\begin{equation}\label{eq:Iexpansion}
 I_{\eps,V}(v(V,\eps))
 =-\betaq|v_0|_q^q-\frac\eps p|v_0|_p^p+o(\eps).
\end{equation}
Together with \eqref{eq:exactscaling} and $\lambda^{-2/(q-2)}\eps(\lambda)=\lambda^{-p/(q-2)}$, this gives \eqref{eq:energyintro}.
\end{proof}

\section{Multibump solutions}\label{sec:gluing}

We obtain multibump solutions from Ackermann's nonlinear superposition principle \cite[Theorem~3.4]{Ackermann}. The construction applies to a nondegenerate critical point of either sign of the energy.

\begin{proposition}\label{prop:gluing}
Let $W\in\calV$, $\lambda>0$, and let $w$ be a nontrivial nondegenerate critical point of $J:=J_{\lambda,W}$. For every $m\in\N$ and $\kappa>0$ there is $R>0$ such that, for all $k_1,\ldots,k_m\in\ZN$ with $\min_{i\ne j}|k_i-k_j|\geq R$, the functional $J$ has a critical point $u$ with
\begin{equation}\label{eq:glueclose}
 \Bigl\|u-\sum_{i=1}^mT_{k_i}w\Bigr\|\leq\kappa,\qquad |J(u)-mJ(w)|\leq\kappa .
\end{equation}
In particular, for every $m\in\N$ the level $mJ(w)$ belongs to the closure of the set of critical values of $J$.
\end{proposition}

\begin{proof}
We apply \cite[Theorem~3.4(a)]{Ackermann} with $A=\{w\}$; its conclusion, that $A$ \emph{generates multibump critical points} in the sense of \cite[Section~1.3]{Ackermann}, is precisely the statement above. Let us check the hypotheses. We equip $E$ with the scalar product $\dual{\cdot}{\cdot}_W$ of Section~\ref{sec:prelim}, which is equivalent to the standard one, and let $\ZN$ act on $E$ by the translations $T_k$; they are isometries (Section~\ref{sec:prelim}). Then
\[
 J(u)=\frac12\dual{Lu}{u}_W-\Psi(u),\qquad L:=P_W^+-P_W^-,\qquad
 \Psi(u):=\frac1p|u|_p^p-\frac\lambda q|u|_q^q,
\]
where $L$ is a self-adjoint, $\ZN$-equivariant isomorphism with $\sigma(L)\subset\{-1,1\}$ (Section~\ref{sec:prelim}). The conditions (F3.1)--(F3.5) of \cite{Ackermann} hold for $\Psi$. Indeed,
by Lemma~\ref{lem:powers}, $\Psi\in C^2(E)$ and $\Psi''$ is H\"older continuous with exponent $\min\{1,q-2\}$ on bounded sets (F3.1), and $\Psi''(u)$ is compact for every $u$ (F3.4);
the gradient of $\Psi$ is weakly sequentially continuous by local compactness of the Sobolev embeddings (F3.3);
$\Psi$, $\Psi'$ and $\Psi''$ have the Brezis--Lieb splitting property by \cite[Lemmas~6.1 and~6.3]{Ackermann}, applied to the power functions $|t|^r$, $f_r$ and $|t|^{r-2}$ with $r\in\{p,q\}$, exactly as in \cite[Section~6.4]{Ackermann} (F3.2);
and $\Psi$ is $\ZN$-invariant (F3.5).
These properties involve only the growth of the two power terms, not the sign of $\Psi$. Finally, since $J''(w)$ is an isomorphism, $w$ is an isolated critical point, and its reduced local degree equals $1\ne0$ by the definition in \cite[Section~2]{Ackermann}.
\end{proof}

\begin{remark}
For a nondegenerate $w$, the proof of \cite[Theorem~3.4]{Ackermann} reduces to a contraction argument around the approximate solution $\sum_iT_{k_i}w$, based on a uniform bound for the inverse of $J''(\sum_iT_{k_i}w)$; see the beginning of \cite[Section~3.2]{Ackermann} and Angenent \cite{Angenent}.
\end{remark}

\begin{corollary}\label{cor:minusinfty}
Let $W$, $\lambda$, $w$ and $J$ be as in Proposition~\ref{prop:gluing}, and assume $J(w)<0$. Then there are pairwise geometrically distinct nontrivial critical points $U_m$ of $J$ with
\begin{equation}\label{eq:diagonal}
 J(U_m)=mJ(w)+o(1),\quad
 |U_m|_2^2=m|w|_2^2+o(1),\quad
 \norm{U_m}^2=m\norm{w}^2+o(1)
 \quad(m\to\infty).
\end{equation}
In particular, $c_W(\lambda)=-\infty$.
\end{corollary}

\begin{proof}
Fix $m\in\N$. Since $T_kw\rightharpoonup0$ in $E$ as $|k|\to\infty$, we have $(w,T_kw)_{L^2}\to0$ and $(w,T_kw)_{H^1}\to0$ as $|k|\to\infty$. Choose $R_m\in\N$ such that Proposition~\ref{prop:gluing} applies with $\kappa=\min\{1/m,|J(w)|/4\}$ and such that $|(w,T_kw)_{L^2}|+|(w,T_kw)_{H^1}|\leq m^{-3}$ for $|k|\geq R_m$. Let $k_i:=iR_me_1$, $i=1,\ldots,m$, let $U_m$ be the critical point given by Proposition~\ref{prop:gluing}, and put $\Sigma_m:=\sum_iT_{k_i}w$. Then $|J(U_m)-mJ(w)|\leq1/m$, and, by the choice of $R_m$,
\[
 |\Sigma_m|_2^2=m|w|_2^2+O(m^{-1}),\qquad \norm{\Sigma_m}^2=m\norm{w}^2+O(m^{-1}).
\]
Since $\norm{U_m-\Sigma_m}\leq1/m$ and $\norm{\Sigma_m}\leq C\sqrt m$, we get $\bigl|\norm{U_m}^2-\norm{\Sigma_m}^2\bigr|\leq C m^{-1/2}$, and similarly for the $L^2$ norms. This proves \eqref{eq:diagonal}.
Since $J(w)<0$, we have $J(U_m)\to-\infty$. Moreover, by the choice of $\kappa$, $J(U_{m+1})\leq mJ(w)-\frac34|J(w)|<mJ(w)-\frac14|J(w)|\leq J(U_m)<0$ for every $m\in\N$; in particular, $U_m\ne0$. The functional $J$ is invariant under $u\mapsto\pm T_ku$, $k\in\ZN$.  Since the energies $J(U_m)$ are strictly decreasing in $m$, the solutions $U_m$ are pairwise geometrically distinct.
\end{proof}

\section{Proofs of Theorems~\ref{thm:open} and~\ref{thm:conditional}}\label{sec:completion}

\begin{proof}[Proof of Theorem~\ref{thm:conditional}]
Let $r_V$, $\eps_0$ and $\lambda_V$ be given by Proposition~\ref{prop:continuation} and Corollary~\ref{cor:branch}. By Lemma~\ref{lem:splitting}(b) we may decrease $r_V$ so that every $W\in L^\infty_{\rm per}(\RN)$ with $|W-V|_\infty<r_V$ belongs to $\calV$. Fix such a $W$.

(a) By Proposition~\ref{prop:continuation} with $\eps=0$, $v(W,0)$ is a nontrivial solution of $L_Wv+f_q(v)=0$ and $A_{W,v(W,0)}=I''_{0,W}(v(W,0))$ is an isomorphism. Hence $W\in\calA_q$.

(b) Let $\lambda\geq\lambda_V$. By Corollary~\ref{cor:branch}, $u_{\lambda,W}$ is a nontrivial nondegenerate critical point of $J_{\lambda,W}$ with negative energy. Corollary~\ref{cor:minusinfty}, applied with $w=u_{\lambda,W}$, gives the sequence $(U_m)$ and \eqref{eq:multintro}.

(c) This is the last statement of Corollary~\ref{cor:branch}.
\end{proof}

\begin{proof}[Proof of Theorem~\ref{thm:open}]
By Theorem~\ref{thm:perturb} there is $V_*\in\calA_q$. Let $r_*:=r_{V_*}$ and $\lambda_*:=\lambda_{V_*}$ be given by Theorem~\ref{thm:conditional}. For $W\in L^\infty_{\rm per}(\RN)$ with $|W-V_*|_\infty<r_*$ we have $W\in\calA_q\subset\calV$, and for $\lambda\geq\lambda_*$ Theorem~\ref{thm:conditional}(b) gives pairwise geometrically distinct solutions $U_m$ with $J_{\lambda,W}(U_m)=mJ_{\lambda,W}(u_{\lambda,W})+o(1)\to-\infty$. Hence $c_W(\lambda)=-\infty$. Since every critical point has finite energy, the infimum in \eqref{eq:c} is not attained, and there is no ground state.
\end{proof}

\begin{remark}
For a solution $v$ of \eqref{eq:defocusing},
\[
 \Phi_V(v)=\betaq|v|_q^q>0,
 \qquad I_{0,V}(v)=-\Phi_V(v)<0.
\]
Minimizing $\Phi_V$ over its nontrivial critical points is therefore not the same as minimizing $I_{0,V}$, and the same distinction applies when a truncated defocusing functional is used to produce a solution of the competing-power equation, as in \cite{Blarge}. Theorem~\ref{thm:open} shows that, for the potentials considered there and large $\lambda$, the critical values of $J_{\lambda,W}$ are unbounded below.
\end{remark}

\section{The ground state level for small \texorpdfstring{$\lambda$}{lambda}}\label{sec:small}

In this section we prove Theorem~\ref{thm:monotone}. We fix $V\in\calV$ and write
\[
 J_\lambda:=J_{\lambda,V},\qquad E^\pm:=E_V^\pm,\qquad P^\pm:=P_V^\pm,\qquad \delta:=\delta_V,
\]
and, in this section only, $\norm{\cdot}$ denotes the spectral norm $\norm{\cdot}_V$ of Section~\ref{sec:prelim}. Thus, for $\lambda\geq0$,
\begin{equation}\label{eq:Jsmall}
 J_\lambda(u)=\frac12\norm{P^+u}^2-\frac12\norm{P^-u}^2-\frac1p|u|_p^p+\frac\lambda q|u|_q^q,
 \qquad \delta|u|_2^2\leq\norm{u}^2 .
\end{equation}
For $e\in E\setminus E^-$ we consider the half-space $\Ehat^-(e):=\{te+v:t\geq0,\ v\in E^-\}$; note that $\Ehat^-(e)=\Ehat^-(P^+e)$. We denote by $\mathcal K_\lambda$ the set of nontrivial critical points of $J_\lambda$, so that $c_V(\lambda)=\inf_{\mathcal K_\lambda}J_\lambda$, and by
\[
 \mathcal N_\lambda:=\{u\in E\setminus E^-:\ J_\lambda(u)>0,\ J'_\lambda(u)u=0,\ J'_\lambda(u)v=0\text{ for all }v\in E^-\}
\]
the Nehari--Pankov manifold. Every $u\in\mathcal N_\lambda\cup\mathcal K_\lambda$ satisfies $J'_\lambda(u)(P^+u-P^-u)=J'_\lambda(u)u-2J'_\lambda(u)P^-u=0$.

We first collect the facts from \cite{Bsmall} that we need.

\begin{lemma}\label{lem:smallfacts}
There are $\lambda_1\in(0,1]$ and $K,\eta_0>0$ such that the following assertions hold for every $\lambda\in(0,\lambda_1)$.
\begin{enumerate}[label=\textup{(\alph*)}]
\item $J_\lambda$ has a ground state, and $c_V(\lambda)>0$;
\item every $u\in\mathcal N_\lambda\cup\mathcal K_\lambda$ satisfies $\norm{u}^2\leq K|u|_p^p$ and $|u|_p^p\leq KJ_\lambda(u)$, and every $u\in\mathcal K_\lambda$ satisfies $\norm{u}\geq\eta_0$;
\item if $(u_n)\subset E$ is bounded, $J'_\lambda(u_n)\to0$ and $\liminf_n\norm{u_n}>0$, then $J_\lambda$ has a nontrivial critical point $u$ with $J_\lambda(u)\leq\liminf_nJ_\lambda(u_n)$.
\end{enumerate}
\end{lemma}

\begin{proof}
(a) This is \cite[Theorem~4.2 and Corollary~4.6]{Bsmall}.

(b) The proof of \cite[Proposition~4.5]{Bsmall} (see also the proof of \cite[Lemma~4.7]{Bsmall}) derives both estimates for a critical point $u$ from the identities $J'_\lambda(u)(P^+u-P^-u)=0$ and $J'_\lambda(u)u=0$ alone; hence they hold on $\mathcal N_\lambda\cup\mathcal K_\lambda$, with $K$ independent of $\lambda\in(0,\lambda_1)$. The lower bound on $\mathcal K_\lambda$ is \cite[Lemma~4.4]{Bsmall}.

(c) This is the argument of the proof of \cite[Theorem~4.2]{Bsmall}, which we recall. Pass to a subsequence along which $J_\lambda(u_n)$ converges to its lower limit. If $(u_n)$ vanished in the sense of Lions, then $|u_n|_p,|u_n|_q\to0$ \cite[Lemma~I.1]{Lions}, and
\[
 \norm{u_n}^2=J'_\lambda(u_n)(P^+u_n-P^-u_n)
 +\intR\bigl(f_p(u_n)-\lambda f_q(u_n)\bigr)(P^+u_n-P^-u_n)\,dx\to0
\]
by H\"older's and Sobolev's inequalities, which is impossible. Hence, after translations by elements of $\ZN$, which preserve $J_\lambda$ and the norm, $u_n\rightharpoonup u\ne0$, and $J'_\lambda(u)=0$. For $w_n:=u_n-u$, the Brezis--Lieb splitting \cite[Lemma~4.9]{Bsmall}, whose proof applies verbatim when $J'_\lambda(u_n)\to0$, gives $J_\lambda(u_n)=J_\lambda(u)+J_\lambda(w_n)+o(1)$ and $J'_\lambda(w_n)\to0$. By \cite[Proposition~4.5]{Bsmall}, $\liminf_nJ_\lambda(w_n)>0$ along every subsequence on which $\norm{w_n}$ stays away from $0$, while $J_\lambda(w_n)\to0$ along every subsequence with $w_n\to0$. Hence $\liminf_nJ_\lambda(w_n)\geq0$ and $J_\lambda(u)\leq\lim_nJ_\lambda(u_n)$.
\end{proof}

The key inequality below is based on a pointwise estimate. For $r>2$, $a,b\in\R$ and $t\geq0$ put
\[
 \varphi_r(a;t,b):=|a|^{r-2}a\Bigl(\frac{t^2-1}2a+tb\Bigr)+\frac{|a|^r}r-\frac{|ta+b|^r}r,
 \qquad d:=(t-1)a+b,
\]
and
\[
 \mathcal Q_r(a,b,d):=|a|^{r-2}(d^2+b^2)+|d|^r .
\]
In the notation of \cite{Bcurl}, $-\varphi_r(a;t,b)=D_r(a;t,b)$; for a general class of nonlinearities, the negativity of the analogous expression is \cite[Lemma~2.2]{SW}. We need the following two-sided bound, valid for all $t\geq0$.

\begin{lemma}\label{lem:pointwise}
For every $r>2$ there are constants $0<c_r\leq C_r$ such that
\[
 c_r\,\mathcal Q_r(a,b,d)\leq-\varphi_r(a;t,b)\leq C_r\,\mathcal Q_r(a,b,d)
 \qquad\text{for all }a,b\in\R,\ t\geq0 .
\]
\end{lemma}

\begin{proof}
If $a=0$, then $d=b$ and $-\varphi_r=|b|^r/r$. Let $a\ne0$, and put $\beta:=b/a$ and $y:=t+\beta$; then $d=a(y-1)$ and $\mathcal Q_r=|a|^r\bigl((y-1)^2+\beta^2+|y-1|^r\bigr)$. By \cite[Lemma~3.1(b)]{Bcurl},
\[
 -\varphi_r(a;t,b)=|a|^r\Bigl(\frac12\beta^2+\vartheta_r(|y|)\Bigr),\qquad
 \vartheta_r(s):=\frac{s^r-1}r-\frac{s^2-1}2,
\]
and by \cite[Lemma~3.1(a)]{Bcurl} there are $0<c\leq C$ such that $c\bigl((s-1)^2+|s-1|^r\bigr)\leq\vartheta_r(s)\leq C\bigl((s-1)^2+|s-1|^r\bigr)$ for $s\geq0$. Since $\bigl||y|-1\bigr|\leq|y-1|$, this gives the upper bound, and also the lower bound if $y\geq0$. If $y<0$, then $\beta=y-t\leq y<0$ because $t\geq0$, so $\beta^2\geq y^2$ and
\[
 \frac12\beta^2+\vartheta_r(|y|)\geq\frac14\beta^2+k(|y|),\qquad k(s):=\frac{s^2}4+\vartheta_r(s).
\]
The function $k$ is positive on $[0,\infty)$, with $k(0)=\frac12-\frac1r$, and $k(s)/s^r\to1/r$ as $s\to\infty$. Hence $k(|y|)\geq c'(1+|y|^r)\geq c''\bigl((y-1)^2+|y-1|^r\bigr)$ for $y<0$, which proves the lower bound.
\end{proof}

We can now prove the key inequality.

\begin{proposition}\label{prop:keyineq}
There is $\lambda_2\in(0,\lambda_1]$ such that, for every $\lambda\in[0,\lambda_2)$ and every $u\in\mathcal N_\lambda$,
\[
 J_\lambda(tu+v)<J_\lambda(u)\qquad\text{for all }t\geq0,\ v\in E^-\text{ with }(t,v)\ne(1,0).
\]
\end{proposition}

\begin{proof}
Let $u\in\mathcal N_\lambda$, $t\geq0$ and $v\in E^-$, and put $d:=(t-1)u+v$. Since $Q_V(u)=\intR(f_p(u)-\lambda f_q(u))u\,dx$, $Q_V(u,v)=\intR(f_p(u)-\lambda f_q(u))v\,dx$ and $Q_V(v)=-\norm{v}^2$, expanding $Q_V(tu+v)$ gives, as in \cite[Proposition~2.3]{SW} and \cite[(3.26)]{Bcurl},
\begin{equation}\label{eq:keyidentity}
 J_\lambda(tu+v)-J_\lambda(u)=-\frac12\norm{v}^2-\Psi_p+\lambda\Psi_q,
 \qquad \Psi_r:=-\intR\varphi_r(u;t,v)\,dx\geq0 .
\end{equation}
For $\lambda=0$ the claim follows directly from \eqref{eq:keyidentity} and Lemma~\ref{lem:pointwise}; see the last step below. Let $\lambda\in(0,\lambda_1)$. By Lemma~\ref{lem:pointwise} with $r=q$, and since $|s|^{q-2}\leq|s|^{p-2}+1$ and $|s|^q\leq|s|^p+s^2$,
\[
 \Psi_q\leq C_q\intR\mathcal Q_q(u,v,d)\,dx
 \leq C_q\intR\bigl(\mathcal Q_p(u,v,d)+2d^2+v^2\bigr)\,dx
 \leq C_q\bigl(c_p^{-1}\Psi_p+2|d|_2^2+|v|_2^2\bigr),
\]
where we used Lemma~\ref{lem:pointwise} with $r=p$ in the last step. Now $|v|_2^2\leq\delta^{-1}\norm{v}^2$ and $|d|_2^2\leq2(t-1)^2|u|_2^2+2|v|_2^2$. By \eqref{eq:Jsmall} and Lemma~\ref{lem:smallfacts}(b), $|u|_2^2\leq\delta^{-1}K|u|_p^p$. Finally, since $(t-1)u=d-v$, Lemma~\ref{lem:pointwise} gives
\begin{equation}\label{eq:tcontrol}
 (t-1)^2|u|_p^p\leq2\intR|u|^{p-2}(d^2+v^2)\,dx\leq2c_p^{-1}\Psi_p .
\end{equation}
Altogether, $\Psi_q\leq C_*(\Psi_p+\norm{v}^2)$ with $C_*$ depending only on $p$, $q$, $\delta$ and $K$. By \eqref{eq:keyidentity},
\[
 J_\lambda(tu+v)-J_\lambda(u)\leq-\Bigl(\frac12-\lambda C_*\Bigr)\norm{v}^2-(1-\lambda C_*)\Psi_p
 \leq-\frac14\norm{v}^2-\frac34\Psi_p
\]
if $\lambda\leq\lambda_2:=\min\{\lambda_1,1/(4C_*)\}$. If $v\ne0$, the right-hand side is negative. If $v=0$ and $t\ne1$, then $\Psi_p>0$ by \eqref{eq:tcontrol}, since $u\ne0$.
\end{proof}

We now use the abstract Nehari--Pankov theorem of \cite[Theorem~2.1]{Bcurl}, a variant of a result of Bartsch and Mederski \cite[Theorem~4.1]{BM15}, \cite[Theorem~4.2]{BM17} in which the nonlinear part of the functional is required to be nonnegative only on the negative space.

\begin{proposition}\label{prop:NP}
After decreasing $\lambda_2$, the following holds for every $\lambda\in[0,\lambda_2)$.
\begin{enumerate}[label=\textup{(\alph*)}]
\item Every nontrivial critical point of $J_\lambda$ belongs to $\mathcal N_\lambda$.
\item For every $e\in E^+\setminus\{0\}$, the restriction of $J_\lambda$ to $\Ehat^-(e)$ has a unique maximum point; it belongs to $\mathcal N_\lambda$.
\item $c_V(\lambda)=\inf_{\mathcal N_\lambda}J_\lambda=\inf_{e\in E^+\setminus\{0\}}\max_{\Ehat^-(e)}J_\lambda$.
\end{enumerate}
\end{proposition}

\begin{proof}
For $\lambda=0$, the nonlinear part of $J_0$ is nonnegative, and (a)--(c) are \cite[Theorem~1.1, Proposition~2.3, Lemma~2.6 and (1.7)]{SW}. Let $\lambda\in(0,\lambda_2)$. By Young's inequality, with $\sigma:=(p-2)/(p-q)$ there is $C_1$ such that $\frac\lambda q|s|^q\leq\frac1{2p}|s|^p+C_1\lambda^\sigma s^2$ for $s\in\R$; cf.\ \cite[(3.9)]{Bcurl}. Put $M:=C_1\lambda^\sigma\delta^{-1}$ and decrease $\lambda_2$ so that $M\leq\frac14$. Following \cite[Proposition~2.3(a)]{Bcurl}, we write
\[
 J_\lambda(u)=\frac12\norm{P^+u}_M^2-I_M(u),\qquad
 \norm{P^+u}_M^2:=(1+2M)\norm{P^+u}^2,
\]
\[
 I_M(u):=\frac12\norm{P^-u}^2+M\norm{P^+u}^2+\frac1p|u|_p^p-\frac\lambda q|u|_q^q .
\]
By \eqref{eq:Jsmall} and the choice of $M$,
\begin{equation}\label{eq:IMlower}
 I_M(u)\geq\frac14\norm{P^-u}^2+\frac1{2p}|u|_p^p\geq0\qquad(u\in E).
\end{equation}
We verify the assumptions of \cite[Theorem~2.1]{Bcurl} with $X=E$, $X^+=E^+$ equipped with $\norm{\cdot}_M$, $\widetilde X=E^-$ and $I=I_M$; note that $\widehat X(e)=\Ehat^-(e)$ and that the Nehari--Pankov manifold of \cite{Bcurl} is $\mathcal N_\lambda$.

(A1) follows from \eqref{eq:IMlower}. (A4) holds because $J_\lambda(\tau e)\geq\frac12\tau^2\norm{e}^2-\frac{\tau^p}p|e|_p^p$ for $e\in E^+$. (B1) follows from \eqref{eq:IMlower}. For (B2), let $t_n\to\infty$ and $P^+u_n\to P^+u\ne0$. By \eqref{eq:IMlower}, $I_M(t_nu_n)/t_n^2\geq\frac14\norm{P^-u_n}^2+\frac{t_n^{p-2}}{2p}|u_n|_p^p$. It suffices to show that every subsequence has a further subsequence along which the right-hand side tends to $\infty$. This is clear if $\norm{P^-u_n}\to\infty$ along it. Otherwise, along a further subsequence, $u_n\rightharpoonup u'$ with $P^+u'=P^+u\ne0$, and Fatou's lemma gives $\liminf_n|u_n|_p^p\geq|u'|_p^p>0$.

For (A2) and (A3), let $P^+u_n\to P^+u$ and $P^-u_n\rightharpoonup P^-u$, and put $z_n:=P^-u_n-P^-u$. Along a subsequence with $u_n\to u$ a.e., the Brezis--Lieb lemma \cite[Theorem~1]{BL} and $u_n-u=z_n+o(1)$ in $E$ give $|u_n|_r^r=|u|_r^r+|z_n|_r^r+o(1)$ for $r\in\{p,q\}$; moreover $\norm{P^-u_n}^2=\norm{P^-u}^2+\norm{z_n}^2+o(1)$. Hence, by \eqref{eq:IMlower} applied to $z_n\in E^-$,
\[
 I_M(u_n)=I_M(u)+I_M(z_n)+o(1)\geq I_M(u)+\frac14\norm{z_n}^2+o(1).
\]
This gives (A2), and if $I_M(u_n)\to I_M(u)$, then $z_n\to0$, i.e.\ $u_n\to u$, which is (A3).

Condition (B3) is equivalent to the inequality of Proposition~\ref{prop:keyineq}; see \cite[(2.3)]{Bcurl}. Finally, $J_\lambda$ is coercive on $\mathcal N_\lambda$, because $\norm{u}^2\leq K|u|_p^p\leq K^2J_\lambda(u)$ there by Lemma~\ref{lem:smallfacts}(b).

Now \cite[Theorem~2.1(a)]{Bcurl} gives (b). By Lemma~\ref{lem:smallfacts}(a), every nontrivial critical point has positive energy, so (a) follows from \cite[Theorem~2.1(c)]{Bcurl}, and $c_V(\lambda)\geq\inf_{\mathcal N_\lambda}J_\lambda$. By \cite[Theorem~2.1(b)]{Bcurl}, $\inf_{\mathcal N_\lambda}J_\lambda=\inf_e\max_{\Ehat^-(e)}J_\lambda$, and there is a bounded sequence $(u_n)\subset\mathcal N_\lambda$ with $J'_\lambda(u_n)\to0$ and $J_\lambda(u_n)\to\inf_{\mathcal N_\lambda}J_\lambda$. Since $\inf_{\mathcal N_\lambda}\norm{P^+u}>0$ by \cite[Theorem~2.1(a)]{Bcurl}, Lemma~\ref{lem:smallfacts}(c) gives a nontrivial critical point $u$ with $J_\lambda(u)\leq\inf_{\mathcal N_\lambda}J_\lambda$. Hence $c_V(\lambda)\leq\inf_{\mathcal N_\lambda}J_\lambda$, which completes the proof of (c).
\end{proof}

\begin{proof}[Proof of Theorem~\ref{thm:monotone}]
Let $\lambda_0:=\lambda_2$, with $\lambda_2$ as in Proposition~\ref{prop:NP}. For $\lambda\in[0,\lambda_0)$ and $e\in E^+\setminus\{0\}$ put
\[
 m_\lambda(e):=\max_{\Ehat^-(e)}J_\lambda=\max_{t\geq0,\ v\in E^-}J_\lambda(te+v)\in(0,\infty).
\]

For $\lambda\in(0,\lambda_0)$, $J_\lambda$ has a ground state $u_\lambda$ by Lemma~\ref{lem:smallfacts}(a); for $\lambda=0$ this is \cite[Theorem~8]{Pankov}, \cite[Theorem~1.1]{SW}. Formula \eqref{eq:minimaxsmall} is Proposition~\ref{prop:NP}(c). Moreover, $u_\lambda\in\mathcal N_\lambda$ by Proposition~\ref{prop:NP}(a), so $P^+u_\lambda\ne0$, $\Ehat^-(u_\lambda)=\Ehat^-(P^+u_\lambda)$, and Proposition~\ref{prop:keyineq} gives
\begin{equation}\label{eq:groundismax}
 c_V(\lambda)=J_\lambda(u_\lambda)=m_\lambda(P^+u_\lambda).
\end{equation}

We now show that $c_V$ is strictly increasing. Let $0\leq\lambda<\mu<\lambda_0$ and $e:=P^+u_\mu$. By Proposition~\ref{prop:NP}(b), $m_\lambda(e)=J_\lambda(w)$ for some $w\in\Ehat^-(e)\cap\mathcal N_\lambda$; in particular $w\ne0$. Since $J_\lambda(w)=J_\mu(w)-\frac{\mu-\lambda}q|w|_q^q<J_\mu(w)$, \eqref{eq:minimaxsmall} and \eqref{eq:groundismax} give
\[
 c_V(\lambda)\leq m_\lambda(e)<J_\mu(w)\leq m_\mu(e)=c_V(\mu).
\]

Next, we show that $c_V$ is right-continuous. Fix $\lambda\in[0,\lambda_0)$ and $e:=P^+u_\lambda$. The function $\mu\mapsto m_\mu(e)$ is a supremum of affine functions of $\mu$, hence convex, and it is finite on $[0,\lambda_0)$. For $\lambda<\mu<\mu_1<\lambda_0$, convexity gives
\[
 m_\mu(e)\leq\frac{\mu_1-\mu}{\mu_1-\lambda}m_\lambda(e)+\frac{\mu-\lambda}{\mu_1-\lambda}m_{\mu_1}(e),
\]
so $\limsup_{\mu\to\lambda^+}m_\mu(e)\leq m_\lambda(e)=c_V(\lambda)$ by \eqref{eq:groundismax}. Since $c_V(\lambda)<c_V(\mu)\leq m_\mu(e)$ for $\mu>\lambda$, by the strict monotonicity of $c_V$ and \eqref{eq:minimaxsmall}, we get $c_V(\mu)\to c_V(\lambda)$ as $\mu\to\lambda^+$.

Finally, we show that $c_V$ is left-continuous. Fix $\lambda\in(0,\lambda_0)$, let $(\mu_n)\subset(0,\lambda)$ be an increasing sequence with $\mu_n\to\lambda^-$, and let $u_n$ be ground states of $J_{\mu_n}$. By the strict monotonicity of $c_V$, the sequence $c_V(\mu_n)$ is increasing and $c_V(\mu_n)\to L$ for some $L\leq c_V(\lambda)$. By Lemma~\ref{lem:smallfacts}(b), $\norm{u_n}^2\leq K|u_n|_p^p\leq K^2c_V(\mu_n)\leq K^2c_V(\lambda)$ and $\norm{u_n}\geq\eta_0$. Moreover,
\[
 J'_\lambda(u_n)=J'_{\mu_n}(u_n)+(\lambda-\mu_n)f_q(u_n)=(\lambda-\mu_n)f_q(u_n)\to0
\]
in $E^*$, and $J_\lambda(u_n)=c_V(\mu_n)+\frac{\lambda-\mu_n}q|u_n|_q^q\to L$. By Lemma~\ref{lem:smallfacts}(c), $J_\lambda$ has a nontrivial critical point $u$ with $J_\lambda(u)\leq L$. Hence $c_V(\lambda)\leq L$, and $c_V(\mu_n)\to c_V(\lambda)$.
\end{proof}

\section*{Acknowledgments}
\noindent
B.~Bieganowski was partly supported by the National Science Centre,
Poland (Grant No. 2022/47/D/ST1/00487).

\medskip

\noindent
\textbf{Data availability.}
The manuscript has no associated data.

\medskip

\noindent
\textbf{Conflict of interest.}
The author declares no conflict of interest.

\medskip

\noindent
\textbf{AI statement.} The author used AI tools (Anthropic Claude,
OpenAI ChatGPT) to assist with manuscript editing and final verification
of the mathematical arguments developed by the author. The author
takes full responsibility for the mathematical correctness and final content
of the manuscript.


\end{document}